\pdfoutput=1
\documentclass[11pt]{article}

\usepackage[margin=1.1in]{geometry}
\usepackage{amsmath,amssymb,amsthm}
\usepackage{mathtools}
\usepackage{booktabs}
\usepackage{multirow}
\usepackage{graphicx}
\usepackage{microtype}
\usepackage{xcolor}
\usepackage[round,authoryear]{natbib}
\usepackage[colorlinks=true,linkcolor=blue!50!black,citecolor=blue!50!black,urlcolor=blue!50!black]{hyperref}

\newtheorem{theorem}{Theorem}[section]
\newtheorem{proposition}[theorem]{Proposition}
\newtheorem{corollary}[theorem]{Corollary}
\newtheorem{lemma}[theorem]{Lemma}

\theoremstyle{definition}
\newtheorem{definition}[theorem]{Definition}
\theoremstyle{remark}
\newtheorem{remark}[theorem]{Remark}

\newcommand{\aP}{\alpha_{+}}
\newcommand{\aM}{\alpha_{-}}

\newcommand{\Areg}{\mathcal{A}_{S}^{\mathrm{reg}}}

\newcommand{\nup}[1]{\nu_{#1}^{+}}
\newcommand{\num}[1]{\nu_{#1}^{-}}
\newcommand{\Fmat}{F}
\newcommand{\bvec}{b}
\newcommand{\kap}{\kappa}
\newcommand{\gfac}{g}

\newcommand{\CR}{\mathrm{CR}}

\newcommand{\vtag}[1]{\textnormal{\footnotesize[verified: \texttt{#1}]}}

\newcommand{\E}{\mathbb{E}}
\newcommand{\Prob}{\mathbb{P}}

\newcommand{\sgn}{\operatorname{sgn}}
\newcommand{\cond}{\operatorname{cond}}
\newcommand{\Var}{\operatorname{Var}}
\newcommand{\Avar}{\operatorname{Avar}}
\newcommand{\Cov}{\operatorname{Cov}}

\newcommand{\rank}{\operatorname{rank}}

\title{Half-Line PATP: Exact Structure of the Two-Sided Extension\\
of a Signed-Parity Fractional Polynomial Dictionary}
\author{Serhii Zabolotnii\thanks{%
Department of Information, Multimedia Technologies and Design, Cherkasy State
Business College, Cherkasy 18028, Ukraine;
State Scientific Research Institute of Armament and Military Equipment
Testing and Certification, Cherkasy, Ukraine;
Department of Cybernetics and Applied Mathematics, Uzhhorod University,
Uzhhorod 88000, Ukraine.
ORCID: 0000-0003-0242-2234. Email: \texttt{zabolotnii.serhii@csbc.edu.ua}.}}
\date{}

\begin{document}

\maketitle

\begin{abstract}
The parametrically adaptive transition polynomial (PATP) is a one-parameter
family of fractional-power estimating dictionaries generated by a frozen
quadratic exponent map. We lift this construction to the half-line. The
same map generates an $(S-1)$-rung ladder on each semi-axis of the
regression residual, with independent controls $(\aP,\aM)$, and produces a
$(2S-1)$-column signed dictionary. We prove its exact structure. The
one-parameter family is an exact diagonal subspace, and the oracle
information gain has an exact Schur-complement form. Reflection of the
noise law permutes the controls, and on symmetric laws the two-sided gain
vanishes exactly at every order. At the double midpoint the dictionary of
any order collapses to rank two, spanned by two expectile-like half-line
directions; under Gaussian noise the whole control surface is exactly
neutral. For fixed regular controls we establish consistency, an
identification radius and asymptotic normality. Specializing a known
rank-one plug-in penalty to the half-line dictionary, the slope is
asymptotically oracle-equivalent and the intercept pays an exact price,
with a falsifiable (and confirmed) coverage prediction. The regular control
domain has the closed form $((S-2)/(2(S-1)),1]$, but a measured
conditioning ceiling empties the usable domain by $S=7$. A Monte Carlo
program run at declared claim levels returns a negative result. Under
equal information budgets, the estimated half-line refinements do not beat
the fixed two-sided base. At $S=3$, choosing the two controls from the data
costs $6$--$33\%$ of variance on asymmetric laws, more than the half-line
margin over the classical fifth-order polynomial estimator. The base's
advantage over maximum likelihood at moderate samples is a nuisance-layer
effect, which we measure by twinning each estimator with its
oracle-nuisance counterpart. What survives is structural: the ladder's
second rung restores unimodality of the efficiency criterion in the split
point, turning an unidentifiable selection problem into an identifiable
one.
\end{abstract}

\section{Introduction}
\label{sec:intro}

Three of the ingredients of this paper are not new. Splitting the exponents
of a power score across the two semi-axes of a residual is published: the
asymmetric exponential power distribution (AEPD) of
\citet{aepd_zhu_zinde_walsh_2009} has a location score consisting of
exactly two half-line signed power columns with free exponents. The
criterion by which a wider set of estimating functions strictly improves
on a narrower one is the moment-redundancy theorem of
\citet{gmm_breusch_qian_schmidt_wyhowski_1999}: a nonzero residual after
projection, in Schur-complement form. The expectile arises as a degenerate
member of a continuously parametrized family of scores; this goes back
through the asymmetric least squares literature to
\citet{expect_newey_powell_1987} and is treated definitively by
\citet{score_ehm_gneiting_jordan_krueger_2016}. None of these three things is
claimed here.

What is claimed is the following. The predecessor of this paper
\citep{kunch_patp_zabolotnii_2026} introduced the parametrically adaptive
transition polynomial (PATP), a one-parameter family of estimating
dictionaries for regression under non-Gaussian noise. A single frozen
quadratic exponent map $\alpha \mapsto p_i(\alpha)$ generates the family.
It deforms the classical integer-power basis of Kunchenko's stochastic
polynomials into a fractional-power basis, with the expectile point as an
interior degeneracy at $\alpha = 1/2$. The present paper lifts that
apparatus to the half-line. The same frozen map generates an
$(S-1)$-rung fractional-power ladder on each semi-axis of the residual,
with an independent control on each side. We prove that the resulting
$(2S-1)$-dimensional dictionary contains the one-parameter PATP family as
an exact $S$-dimensional diagonal subspace and is exactly neutral on
symmetric laws at every order. The rank-one oracle-to-feasible covariance
penalty of the plug-in is not ours either. It is the classical two-step
mechanism for a non-orthogonal nuisance \citep{gmm_newey_mcfadden_1994},
proved for stochastic-polynomial dictionaries in
\citet{kunch_rankone_zabolotnii_2026}, and we only specialize it. The
contribution is the exact geometry of this two-sided dictionary. It is not
a redundancy criterion, not the half-line split itself, not the plug-in
penalty, and not a claim of a uniformly better estimator.

The comparison philosophy of the paper governs how every Monte Carlo table
should be read, so we state it here. Estimators built on
stochastic-polynomial dictionaries are, by design, sub-optimal in the limit
of a known density. Their rationale runs through the Kunchenko school from
its origins in Volterra-series methodology
\citep{kunch_volterra_history_2026} and is consonant with the theory of
optimal estimating functions \citep{oef_godambe_1960,oef_godambe_heyde_1987}.
It is \emph{quasi-efficiency under a priori uncertainty}: the method
concedes the Cram\'er--Rao bound in exchange for a non-informative layer
that is far cheaper to estimate, a handful of moments rather than a full
density. A comparison with maximum likelihood at a single sample size
conflates two quantities that decay at different rates: the asymptotic
efficiency of the score and the finite-sample price of estimating each
method's nuisance layer. We therefore report comparisons as trajectories
toward each method's own asymptote. We also measure the nuisance price
directly, by running every estimator twice on identical draws: once
feasible, once with its nuisance layer replaced by population values. The
feasible-versus-oracle-nuisance comparison is standard in two-step
estimation \citep{gmm_newey_mcfadden_1994}; here we use it to turn the
school's quasi-efficiency argument into a measured number.

The paper is theorem-first. Its empirical findings are reported at declared
claim levels (algebraic, oracle, feasible-fixed, adaptive), and negative
results are retained. Three of these findings shape the paper. At the
oracle level, the decisive wins of the half-line ladder over a free split
point all lie on symmetric laws. There our own neutrality theorem says the
two-sided construction contributes nothing, so the credit belongs to the
one-parameter family. At the feasible level, under an equal information
budget, no estimated half-line refinement of the fixed two-sided base
survives. Added dimension is cheap, an estimated control is expensive, and
the oracle ranking inverts. What does survive is structural. At $S=2$ the
population efficiency criterion in the split point $k$ is provably
non-unimodal on part of the panel, with twin minima forced by our own
reflection theorem. The ladder's next rung restores a unique interior
minimum at the mode in every panel cell. The role of the ladder is
identifiability of the split, not efficiency.

The specific contributions are as follows.
\begin{enumerate}
\item \textbf{Exact structure} (Section~\ref{sec:structure}): nesting of PATP
  as the diagonal (T1); reflection equivariance (T2); an exact
  Schur-complement form for the two-sided information gain, with equality
  characterized (T3); exact symmetric neutrality at every order (T4); the
  corrected midpoint degeneracy theorem (T5, T6), by which the
  double-midpoint dictionary of any order $S \ge 2$ has generic rank $2$,
  not the previously conjectured $2S-2$, and is spanned by two
  expectile-like half-line directions; Gaussian neutrality over the whole
  control surface (T7); scale and reflection invariance of the variance
  factor (T8); and a closed form for the minimal system $S=2$ with four
  exact reductions (CF-1).
\item \textbf{Exact regularity} (Section~\ref{sec:regularity}): the regular
  control domain is $((S-2)/(2(S-1)),1]$ in closed form. A measured
  conditioning ceiling, $\cond(F) \sim C_S\,|\alpha - 1/2|^{-2(S-1)}$,
  empties the usable part of the domain by $S=7$. Every ``for any $S$'' in
  this paper is therefore algebraically unbounded but numerically confined
  to $S \le 6$, comfortably $S \le 4$.
\item \textbf{Fixed-control asymptotics} (Section~\ref{sec:asymptotics}):
  consistency with an explicit identification radius (global uniqueness is
  disproved, T9$'$) and oracle asymptotic normality (T10). As corollaries
  of the rank-one plug-in theorem of \citet{kunch_rankone_zabolotnii_2026}
  (T11) we obtain exact oracle equivalence of the slope in the primary
  design and an exact, predictable price for the intercept (T11$'$--T13),
  including a falsifiable coverage prediction confirmed by simulation.
\item \textbf{The identifiability role of the ladder}
  (Section~\ref{sec:kink}): a population-level characterization of when the
  efficiency criterion in the split point is unimodal, an explicit
  counterexample class at $S=2$ whose twin optima are forced by T2, and its
  repair at $S=3$ across the entire panel. The repair is a population
  statement; it does not make data-driven choice of the controls pay
  (Section~\ref{sec:s3feasible}).
\item \textbf{A feasible study with negative results}
  (Section~\ref{sec:montecarlo}): an equal-budget ablation in which the
  estimated refinements lose to the fixed base, and a feasible study at
  $S=3$ in which the two-control selector costs more than the half-line
  margin over classical fifth-order PMM. The oracle-nuisance
  decomposition prices each method's non-informative layer. The moment
  layers burn out by $N \approx 10^3$, while the MLE layer on a boundary
  cell never decays.
\item \textbf{Proofs and machine verification}
  (Appendices~\ref{app:proofs} and~\ref{app:repro}): every statement is
  proved in the text or in Appendix~\ref{app:proofs}. Every theorem
  carries a symbolic or quadrature verification tag in the project's gate
  scripts, and the pointwise algebra of the exponent map, basis,
  reflection, degeneracy and regular domain is additionally formalized in
  Lean~4.
\end{enumerate}

Section~\ref{sec:related} places the construction against the asymmetric
loss, two-piece, estimating-function and fractional-moment literatures.
Sections~\ref{sec:dictionary}--\ref{sec:asymptotics} develop the theory;
Sections~\ref{sec:kink}--\ref{sec:montecarlo} report the experimental
program; Section~\ref{sec:discussion} states limitations, including the
standing hold on adaptive selection and the negative Cauchy stress test.
\section{Related work}
\label{sec:related}

\paragraph{Asymmetric loss and parametrized score families.}
The lineage of asymmetric estimating equations runs from regression quantiles
\citep{quant_koenker_bassett_1978} and the discontinuous-density maximum
likelihood of \citet{expect_aigner_amemiya_poirier_1976} through asymmetric
least squares and expectiles \citep{expect_newey_powell_1987},
$M$-quantiles \citep{expect_breckling_chambers_1988}, and $L_p$-quantiles
\citep{expect_chen_1996}, to modern continuously-powered variants such as the
$k$th-power expectile \citep{expect_jiang_lin_zhou_2021}, extreme expectiles
\citep{expect_daouia_girard_stupfler_2018}, and composite quantile regression
\citep{quant_zou_yuan_2008}. \citet{score_ehm_gneiting_jordan_krueger_2016}
give the definitive treatment of quantiles and expectiles as elicitable
functionals with parametrized families of consistent scoring functions. Our
midpoint degeneracy theorem (T5/T6) belongs to this territory. At the
double midpoint the entire dictionary, of any order, collapses onto two
expectile-like half-line directions, so the expectile appears here too as the
degenerate member of a parametrized family; the mechanism belongs to this
literature. What this literature does not contain is a multi-column
fractional ladder on each semi-axis with exponents tied by one frozen map.

\paragraph{Two-piece and asymmetric power families.}
The dictionary is half-line adaptive in the sense of the two-piece families
\citep{twopiece_rubio_steel_2015,aepd_zhu_zinde_walsh_2009}, but the split
parametrizes an \emph{estimating dictionary} rather than a density, and the
split point is not constrained to the mode. The first restriction separates
this construction from distributional models estimated by maximum
likelihood. The second follows from our own results
(Section~\ref{sec:kink}): at $S=2$ the population-optimal split sits off
the mode, in a mirror pair. The relation to the AEPD needs care, because
the AEPD location score is itself two half-line signed power columns, in
effect the $S=2$ block of this dictionary without its linear anchor. The
difference is \emph{dimension versus freedom}. The AEPD grants each
semi-axis one column with a free exponent; HL-PATP grants each semi-axis
$S-1$ columns whose exponents are tied by the frozen quadratic map. We test
which concession wins in Section~\ref{sec:montecarlo}, in both directions
and at declared claim levels.

\paragraph{Estimating functions and moment redundancy.}
The oracle comparisons in this paper are projection statements in the space
of estimating functions, in the tradition of
\citet{oef_godambe_1960,oef_godambe_heyde_1987} and the large-sample theory
of \citet{gmm_newey_mcfadden_1994}. The criterion for when enlarging the
dictionary strictly helps is the redundancy theorem of
\citet{gmm_breusch_qian_schmidt_wyhowski_1999}. The criterion is theirs.
Ours is the verification that in this dictionary the criterion's residual
vanishes identically under the relevant symmetries (T4, T7), so that
asymmetry of the law is necessary but not sufficient for a strict
two-sided gain.

\paragraph{Fractional moments.}
Fractional lower-order moments have a long signal-processing history
\citep{flom_shao_nikias_1993}, primarily as robustness devices for
heavy-tailed and $\alpha$-stable noise. Here fractional powers arise as a
continuously deformable estimating basis, and we make no robustness claim;
the infinite-variance panel in
Section~\ref{sec:montecarlo} is reported as a negative stress test.

\paragraph{The Kunchenko school.}
The integer-power stochastic polynomial apparatus, its polynomial
maximization method, and the school's guiding concept of quasi-efficiency
relative to maximum likelihood under a priori uncertainty are surveyed in
\citet{kunch_volterra_history_2026}; the one-parameter fractional
deformation that this paper extends is \citet{kunch_patp_zabolotnii_2026}.
The school's monographs and dissertation corpus (1970--2006) are not
digitized for full-text search; on the author's reading of that corpus,
fractional-power bases do not appear in it. The present paper continues
that program's methodology, including its habit of comparing against
maximum likelihood only with an explicit account of what each method must
estimate. It does not compete with distributional modelling on that
modelling's own terms.
\section{The two-sided dictionary}
\label{sec:dictionary}

\subsection{Setting and notation}
\label{sec:notation}

Let $\xi$ be a real random variable with
\begin{equation}
\E\xi = 0, \qquad 0 < c_2 = \E\xi^2 < \infty,
\end{equation}
and write $\xi^{+} = \max(\xi,0)$, $\xi^{-} = \max(-\xi,0)$. One-sided
fractional moments are
\begin{equation}
\nup{q} = \E\bigl[|\xi|^q \mathbf{1}\{\xi>0\}\bigr], \qquad
\num{q} = \E\bigl[|\xi|^q \mathbf{1}\{\xi<0\}\bigr], \qquad
\nu_q = \nup{q}+\num{q}, \qquad \sigma_q = \nup{q}-\num{q}.
\end{equation}

The following standing assumptions are used throughout.

\begin{itemize}
\item[\textbf{(A0)}] \emph{Frozen exponent map.} For $i \ge 2$ and
$\alpha \in [0,1]$,
\begin{equation}
\label{eq:map}
p_i(\alpha) \;=\; \frac{1}{i} + \Bigl(4 - i - \frac{3}{i}\Bigr)\alpha
              + \Bigl(2i - 4 + \frac{2}{i}\Bigr)\alpha^2 .
\end{equation}
This is the map of \citet{kunch_patp_zabolotnii_2026}, carried over without
change; reparametrizing it would define a different family.
\item[\textbf{(A1)}] \emph{Nondegenerate two-sided law.} $\Prob(\xi>0)>0$,
$\Prob(\xi<0)>0$, and $\xi$ is not a.s.\ constant on either half-line.
\item[\textbf{(A2)}] \emph{Regular controls.} $\aP,\aM \in \Areg$
(Proposition~\ref{prop:regdomain} below), so every exponent in play exceeds
$1/2$.
\item[\textbf{(A3)}] \emph{Moment envelope.} $\nu_r < \infty$ for
$r = 2p_{\max}$, $1+p_{\max}$, $2$, where
$p_{\max} = \max_i \max\bigl(p_i(\aP), p_i(\aM)\bigr)$.
\end{itemize}

\begin{definition}[HL-PATP dictionary]
\label{def:dictionary}
The HL-PATP dictionary of order $S \ge 2$ at controls $(\aP,\aM)$ is the
$(2S-1)$-vector
\begin{equation}
\label{eq:dict}
z_S(\xi) = \bigl( \xi,\; \varphi_2^{+},\dots,\varphi_S^{+},\;
                  \varphi_2^{-},\dots,\varphi_S^{-} \bigr)^{\!\top},
\qquad
\begin{aligned}
\varphi_i^{+}(\xi) &= (\xi^{+})^{p_i(\aP)} - \nup{p_i(\aP)},\\
\varphi_i^{-}(\xi) &= -(\xi^{-})^{p_i(\aM)} + \num{p_i(\aM)},
\end{aligned}
\end{equation}
with normal system
\begin{equation}
\Fmat = \E[z z^{\top}], \quad
\bvec = \E\Bigl[\frac{\partial z}{\partial \xi}\Bigr], \quad
h = \Fmat^{-1}\bvec, \quad
\psi = h^{\top} z, \quad
\kap = \bvec^{\top}\Fmat^{-1}\bvec,
\end{equation}
and variance factor $\gfac = 1/(c_2\kap)$: for the estimators of
Section~\ref{sec:asymptotics}, $\gfac$ is the asymptotic slope-variance
ratio against ordinary least squares, so $\gfac \le 1$ is a gain and
$\gfac = 1$ is neutrality.
\end{definition}

Wherever $h$, $\kap$ or $\gfac$ appear, $\Fmat \succ 0$ is assumed; (A1)
alone does not give it, since a law with finitely many support points on a
half-line makes distinct powers collinear there. It holds whenever $\xi$ has
a density and $\aP, \aM \ne 1/2$: by Proposition~\ref{prop:anchors} the
exponents in play are then pairwise distinct and different from $1$, so a
linear combination of the columns that vanishes on a set of positive
measure in either open half-line is a vanishing combination of distinct
powers and a constant, hence trivial. At a midpoint control the canonical
reduced basis of Theorem~\ref{thm:t5} replaces \eqref{eq:dict}.

The signed-parity (Form-B) convention of the anchor paper survives in the
minus sign of $\varphi_i^{-}$: on the diagonal the two half-line rungs sum to
the signed power $\sgn(\xi)|\xi|^{p}$ (Theorem~\ref{thm:t1}). Two identities
make the apparatus self-dual and are used constantly:
\begin{equation}
\label{eq:selfdual}
\E[\psi^2] = h^{\top}\Fmat h = \bvec^{\top}\Fmat^{-1}\bvec = \kap,
\qquad
\E[\psi'] = h^{\top}\bvec = \kap .
\end{equation}

\begin{lemma}[variational form of $\kap$]
\label{lem:variational}
With $h = \Fmat^{-1}\bvec$ and $\kap = \bvec^{\top}\Fmat^{-1}\bvec$ as in
Definition~\ref{def:dictionary}, for any vector $\bvec$ and symmetric
$\Fmat$: if $\Fmat \succ 0$ then
$\kap = \sup_{w \ne 0} (w^{\top}\bvec)^2 / (w^{\top}\Fmat w)$; if moreover
$\bvec \ne 0$, the supremum is attained exactly on the nonzero multiples of
$h = \Fmat^{-1}\bvec$. \vtag{T1a}
\end{lemma}

\begin{proof}
Cauchy--Schwarz in the $\Fmat$-inner product:
$(w^{\top}\bvec)^2 = (w^{\top}\Fmat\,\Fmat^{-1}\bvec)^2
\le (w^{\top}\Fmat w)(\bvec^{\top}\Fmat^{-1}\bvec)$,
with equality iff $w \propto \Fmat^{-1}\bvec$. If $\bvec = 0$ both sides
vanish for every $w$ and $\kap = 0$.
\end{proof}

\begin{lemma}[dictionary reduction]
\label{lem:reduction}
Let $\tilde z = L z$ with $L$ of full row rank. Then
$\tilde\Fmat = L\Fmat L^{\top}$ and $\tilde\bvec = L\bvec$; if
$\Fmat \succ 0$, then $\tilde\Fmat \succ 0$ and $\tilde\kap \le \kap$.
\vtag{T1a}
\end{lemma}

\begin{proof}
The first two claims are linearity of $\E$ and of $\partial/\partial\xi$.
Full row rank makes $L^{\top}$ injective, so $\Fmat \succ 0$ gives
$\tilde\Fmat \succ 0$. Then Lemma~\ref{lem:variational} applies to both
dictionaries and exhibits $\tilde\kap$ as the same supremum restricted to
$w \in \operatorname{range}(L^{\top})$.
\end{proof}

\begin{proposition}[exact cross-half block]
\label{prop:crossblock}
Order the rungs so that $\Fmat$ has blocks
$(\text{anchor},\,+,\,-)$. Because the supports of $\xi^{+}$ and $\xi^{-}$
are disjoint, the covariance block between the two half-line ladders is the
outer product of the centring constants,
\begin{equation}
\Fmat_{+-} \;=\; m_{+} m_{-}^{\top}, \qquad
(m_{\pm})_i = \nu^{\pm}_{p_i(\alpha_\pm)},
\end{equation}
hence $\rank \Fmat_{+-} \le 1$.
\end{proposition}

\begin{proof}
$\E[\varphi_i^{+}\varphi_j^{-}]
= \E[((\xi^{+})^{p_i}-m_{+,i})(-(\xi^{-})^{p_j}+m_{-,j})]$; the product
$(\xi^{+})^{p_i}(\xi^{-})^{p_j}$ vanishes pointwise, leaving
$m_{+,i}m_{-,j}$.
\end{proof}

\subsection{Claim levels and machine verification}
\label{sec:levels}

Every statement in this paper carries one of five levels, and results are
never promoted across levels without their own proof:
\emph{algebraic} (pointwise or matrix identities), \emph{oracle}
(population quantities, known law), \emph{feasible-fixed} (estimated
nuisance quantities, controls fixed in advance), \emph{adaptive} (controls
chosen from data), and \emph{deployable}. The experimental sections respect
the same ladder: an oracle table is never quoted as evidence for a feasible
claim. Adaptive selection in particular remains on hold in this paper, for
the boundary reason given in Section~\ref{sec:kink}.

Each theorem below also carries a verification tag, e.g.\ \vtag{T3a}: the
name of a machine check---symbolic where the statement is an identity of the
exponent map, quadrature-based where it is a population identity for
concrete laws---in the project's gate script, which must pass for the
statement to be listed as proved. The pointwise algebra of the exponent map,
basis, reflection, midpoint degeneracy, and regular domain is additionally
formalized in Lean~4 (Appendix~\ref{app:repro}). Neither kind of check is a
measure-theoretic or asymptotic-statistical proof; the proofs are the ones
printed here.
\section{Exact structure of the extension}
\label{sec:structure}

Proofs that do not follow their statement in Sections~\ref{sec:structure}
and~\ref{sec:asymptotics} are collected in Appendix~\ref{app:proofs}.

\subsection{The frozen exponent map}

\begin{proposition}[anchors and separation]
\label{prop:anchors}
For $i, j \ge 2$, $i \ne j$, on $\alpha \in [0,1]$:
\begin{enumerate}
\item $p_i(0) = 1/i$, \quad $p_i(1/2) = 1$, \quad $p_i(1) = i$;
\item $p_i(\alpha) = 1$ only at $\alpha = 1/2$; the second root is
  $-1/(i-1) < 0$;
\item $p_i(\alpha) = p_j(\alpha)$ only at $\alpha = 1/2$; the second root is
  $-1/(ij-1) < 0$.
\end{enumerate}
\vtag{P1, P4, P5}
\end{proposition}

\begin{proof}
Multiplying \eqref{eq:map} by $i$ and using $i^2 - 4i + 3 = (i-1)(i-3)$,
\begin{equation}
\label{eq:mapi}
i\,p_i(\alpha) = 1 - (i-1)(i-3)\,\alpha + 2(i-1)^2\alpha^2 .
\end{equation}
For (2), $i\,p_i(\alpha) = i$ is a quadratic with roots $1/2$ and, by Vieta,
$-1/(i-1)$. For (3), writing $w = 1/(ij)$ and $v = j - i$, direct expansion
gives $p_i - p_j = v\,[\,w + (1-3w)\alpha - 2(1-w)\alpha^2\,]$, whose bracket
vanishes at $\alpha = 1/2$ and at $-w/(1-w) = -1/(ij-1)$. Both second roots
are negative for $i,j \ge 2$, hence outside $[0,1]$.
\end{proof}

This is the exact sense in which $\alpha = 1/2$ is the \emph{only}
degeneracy of the frozen map on $[0,1]$: it is simultaneously the collision
point of all rungs and the point where every rung equals the linear anchor.
Everything in Section~\ref{sec:midpoint} flows from this.

\subsection{Nesting and the Schur form of the gain}

\begin{theorem}[T1: exact nesting of PATP]
\label{thm:t1}
With $\varphi_i^{\pm}$ as in Definition~\ref{def:dictionary} (note the
minus sign in $\varphi_i^{-}$) and $\sigma_q = \nup{q} - \num{q}$, on the
diagonal $\aP = \aM = \alpha$, for every $i \ge 2$,
\begin{equation}
\label{eq:nesting}
\varphi_i^{+}(\xi) + \varphi_i^{-}(\xi)
  = \sgn(\xi)\,|\xi|^{p_i(\alpha)} - \sigma_{p_i(\alpha)} .
\end{equation}
Consequently, with $L = \bigl[\begin{smallmatrix}1 & 0 & 0\\ 0 & I_{S-1} &
I_{S-1}\end{smallmatrix}\bigr]$ of full row rank $S$, the centred Form-B
PATP dictionary satisfies $z_S^{\mathrm{PATP}}(\xi;\alpha) = L\,
z_S(\xi;\alpha,\alpha)$, and therefore
\begin{equation}
\Fmat^{\mathrm{PATP}} = L\Fmat L^{\top}, \qquad
\bvec^{\mathrm{PATP}} = L\bvec, \qquad
\kap_{\mathrm{HL}}(\alpha,\alpha) \ge \kap_{\mathrm{PATP}}(\alpha), \qquad
\gfac_{\mathrm{HL}}(\alpha,\alpha) \le \gfac_{\mathrm{PATP}}(\alpha).
\end{equation}
\vtag{T1a, T1b, T1c}
\end{theorem}

\begin{proof}
For $p > 0$ (by (A2) every exponent in play exceeds $1/2$),
$(\xi^{+})^p - (\xi^{-})^p = \sgn(\xi)|\xi|^p$ pointwise (both
sides vanish at $\xi = 0$), and the centring constants combine as
$-\nup{p} + \num{p} = -\sigma_p$, giving \eqref{eq:nesting}. The matrix
statements and the $\kap$ inequality are Lemma~\ref{lem:reduction}, under
the standing $\Fmat \succ 0$; the $\gfac$ inequality follows because
$\gfac = 1/(c_2\kap)$ with the same $c_2$ for both dictionaries.
\end{proof}

The one-parameter family of \citet{kunch_patp_zabolotnii_2026} is thus an
exact $S$-dimensional subspace of the $(2S-1)$-dimensional HL-PATP space,
recovered by summing the two half-line rungs. Nesting is a \emph{subspace}
statement; by itself it gives ``$\ge$'', never ``$>$''. The next theorem
supplies the exact condition for strictness.

\begin{theorem}[T3: exact Schur form of the information gain]
\label{thm:t3}
Partition any dictionary as $z = (z_1, z_2)$ with $\Fmat \succ 0$. Then
\begin{equation}
\label{eq:schur}
\kap = \kap_1 + \tilde\bvec^{\top} \Sigma^{-1} \tilde\bvec, \qquad
\Sigma = \Fmat_{22} - \Fmat_{21}\Fmat_{11}^{-1}\Fmat_{12}, \qquad
\tilde\bvec = \bvec_2 - \Fmat_{21}\Fmat_{11}^{-1}\bvec_1,
\end{equation}
where $\kap_1 = \bvec_1^{\top}\Fmat_{11}^{-1}\bvec_1$. Since
$\Sigma \succ 0$, the increment is nonnegative, and
\begin{equation}
\label{eq:strict}
\kap > \kap_1 \iff \tilde\bvec \ne 0 .
\end{equation}
\vtag{T3a, T3b}
\end{theorem}

\begin{proof}
Block inversion of $\Fmat$ gives
$\Fmat^{-1} = \bigl[\begin{smallmatrix}
\Fmat_{11}^{-1} + v\Sigma^{-1}v^{\top} & -v\Sigma^{-1}\\
-\Sigma^{-1}v^{\top} & \Sigma^{-1}\end{smallmatrix}\bigr]$
with $v = \Fmat_{11}^{-1}\Fmat_{12}$. Substituting into
$\bvec^{\top}\Fmat^{-1}\bvec$ and collecting terms yields
$\kap_1 + (\bvec_2 - v^{\top}\bvec_1)^{\top}\Sigma^{-1}
(\bvec_2 - v^{\top}\bvec_1)$; $\Sigma \succ 0$ follows from $\Fmat \succ 0$.
\end{proof}

The redundancy criterion \eqref{eq:strict} is
\citet{gmm_breusch_qian_schmidt_wyhowski_1999}; we restate it because the
rest of the paper consists in verifying, law by law and symmetry by
symmetry, whether the residual $\tilde\bvec$ vanishes in \emph{this}
dictionary.

\begin{corollary}[T3$'$: HL-PATP over PATP on the diagonal]
\label{cor:t3prime}
Apply the invertible reparametrization
$T = \bigl[\begin{smallmatrix}1&0&0\\ 0&I&I\\
0&I&-I\end{smallmatrix}\bigr]$---legitimate because $\kap$ is invariant
under invertible linear changes of dictionary. The first $S$ rows are the
PATP columns of Theorem~\ref{thm:t1}; the last $S-1$ rows are the
\emph{difference directions} $d_i = \varphi_i^{+} - \varphi_i^{-}$. Then
\begin{equation}
\kap_{\mathrm{HL}}(\alpha,\alpha)
 = \kap_{\mathrm{PATP}}(\alpha) + \tilde\bvec_d^{\top}\Sigma_d^{-1}\tilde\bvec_d,
\end{equation}
and the gain is strict iff $\tilde\bvec_d \ne 0$.
\end{corollary}

Asymmetry of the law is neither necessary nor sufficient for a strict gain:
what is necessary and sufficient is a nonzero residual sensitivity of the
difference block after projecting out the PATP block.

\subsection{Exact neutralities}

\begin{theorem}[T4: symmetric neutrality at every order]
\label{thm:t4}
Let $z$ be the dictionary of Definition~\ref{def:dictionary}, let $\xi$
be symmetric ($\xi \stackrel{d}{=} -\xi$),
$\aP = \aM = \alpha \in \Areg$, and $\Fmat \succ 0$. Then for every
$S \ge 2$:
\begin{enumerate}
\item the difference block is $\Fmat$-orthogonal to the PATP block;
\item the difference block has zero sensitivity, $\bvec_d = 0$;
\item hence $\kap_{\mathrm{HL}}(\alpha,\alpha) = \kap_{\mathrm{PATP}}(\alpha)$
  and $\gfac_{\mathrm{HL}} = \gfac_{\mathrm{PATP}}$;
\item the optimal weights satisfy $h_i^{+} = h_i^{-}$.
\end{enumerate}
\vtag{T4a, T4b, T4c}
\end{theorem}

\begin{proof}
Under symmetry $\nup{q} = \num{q} = \nu_q/2$ and $\sigma_q = 0$. In the
sum/difference basis of Corollary~\ref{cor:t3prime},
$s_i(\xi) = \sgn(\xi)|\xi|^{p_i}$ is odd and
$d_i(\xi) = |\xi|^{p_i} - \nu_{p_i}$ is even, alongside the odd anchor
$\xi$. Products of an even and an odd function are odd, and a symmetric law
integrates odd functions to zero, so $\Fmat_{ds} = 0$. The derivative
$d_i'(\xi) = p_i\sgn(\xi)|\xi|^{p_i - 1}$ is odd, so $\bvec_d = 0$. Then
$\tilde\bvec_d = \bvec_d - \Fmat_{ds}\Fmat_{ss}^{-1}\bvec_s = 0$ and
Theorem~\ref{thm:t3} gives a zero increment. The weight statement follows
because the optimal weight on every difference direction is zero.
\end{proof}

The exact scope matters: neutrality holds \emph{on the diagonal}. It is not
a proof that the diagonal is the global optimum over $(\aP,\aM)$ for
symmetric laws; that remains open.

\begin{theorem}[T7: Gaussian neutrality over the whole surface]
\label{thm:t7}
Let $\xi \sim N(0, c_2)$ with $c_2 > 0$, let every column of $z$ be locally absolutely
continuous with $\E|z_j'| < \infty$ (guaranteed by $p_i > 0$), let
$\Fmat \succ 0$, and let $\xi \in \operatorname{span}(z)$. The last
condition holds for the dictionary \eqref{eq:dict}, whose first column is
$\xi$, and for every reduced basis used in this paper; it cannot be
dropped (for $z = \xi^3$ one gets $\kap = 3/(5c_2)$). Then
\begin{equation}
\bvec = \frac{\E[\xi z]}{c_2}, \qquad
h = \frac{v}{c_2} \text{ where } v^{\top}z = \xi \text{ a.s.}, \qquad
\psi(\xi) = \frac{\xi}{c_2}, \qquad
\kap = \frac{1}{c_2}, \qquad \gfac = 1 .
\end{equation}
\vtag{T7a, T7b, T7c}
\end{theorem}

\begin{proof}
Stein's identity $\E[\xi f(\xi)] = c_2\E[f'(\xi)]$ applied columnwise gives
$\bvec_j = \E[\xi z_j]/c_2$. Since $\xi \in \operatorname{span}(z)$ there is
$v$ with $v^{\top}z = \xi$, so $\E[\xi z] = \Fmat v$ and
$\bvec = \Fmat v/c_2$. Hence $h = v/c_2$, $\psi = \xi/c_2$, and
$\kap = \bvec^{\top}h = v^{\top}\Fmat v/c_2^{2} = \Var(\xi)/c_2^2 = 1/c_2$,
so $\gfac = 1/(c_2\kap) = 1$.
\end{proof}

The theorem is stated basis-free on purpose: the naive form
$\bvec = \Fmat e_1/c_2$ is false in reduced bases where $\xi$ is not itself
a column. It holds at \emph{every} admissible $(\aP,\aM)$, not only on the
diagonal: under Gaussian errors the whole HL-PATP control surface is flat at
$\gfac \equiv 1$ (Figure~\ref{fig:surface} verifies this to $10^{-9}$ on the
archived oracle sweep). There is no population signal for any adaptive
selector to find under Gaussian noise, so every apparent Gaussian
``activation'' is a finite-sample artefact with a known population target.

\subsection{Reflection and scale}

\begin{theorem}[T2: reflection equivariance]
\label{thm:t2}
Let $\xi^{*} = -\xi$ and let $P$ be the permutation swapping the two
half-line blocks and fixing the anchor. Then, as functions,
$z^{(\xi^{*})}(u) = -P z^{(\xi)}(-u)$ with the controls exchanged, and
\begin{equation}
\Fmat_{\xi^{*}}(\aP,\aM) = P\,\Fmat_{\xi}(\aM,\aP)\,P^{\top}, \qquad
\bvec_{\xi^{*}}(\aP,\aM) = P\,\bvec_{\xi}(\aM,\aP), \qquad
\gfac_{\xi^{*}}(\aP,\aM) = \gfac_{\xi}(\aM,\aP).
\end{equation}
\vtag{T2a, T2b}
\end{theorem}

\begin{proof}
$(\xi^{*})^{+} = \xi^{-}$, $(\xi^{*})^{-} = \xi^{+}$ and
$\nu_q^{\pm}(\xi^{*}) = \nu_q^{\mp}(\xi)$ give
$\varphi_i^{+,(\xi^{*})}(u) = -\varphi_i^{-,(\xi)}(-u)$ and symmetrically.
Writing $R = -P$ (a signed permutation, $RR^{\top} = I$),
$\Fmat_{\xi^{*}} = R\Fmat_{\xi}R^{\top} = P\Fmat_{\xi}P^{\top}$ since the
signs cancel. Differentiating $z^{(\xi^{*})}(u) = R z^{(\xi)}(-u)$ produces
a factor $-1$, so $\bvec_{\xi^{*}} = -R\bvec_{\xi} = P\bvec_{\xi}$; then
$\kap_{\xi^{*}} = \kap_{\xi}$, and $c_2$ is reflection invariant.
\end{proof}

Reflection of the law therefore acts on the control square by the
involution $(\aP,\aM) \mapsto (\aM,\aP)$. In Section~\ref{sec:kink} this
identity \emph{forces} the optima of a selection criterion into mirror
pairs, and so causes an identifiability failure at $S = 2$.

\begin{theorem}[T8: scale invariance]
\label{thm:t8}
For $\xi^{*} = s\xi$, $s > 0$, with
$D = \operatorname{diag}(s, s^{p_2^{+}}, \dots, s^{p_S^{-}})$:
$\Fmat^{*} = D\Fmat D$, $\bvec^{*} = s^{-1}D\bvec$, hence
$\kap^{*} = s^{-2}\kap$, $c_2^{*} = s^{2}c_2$ and $\gfac^{*} = \gfac$.
\vtag{T8}
\end{theorem}

\begin{proof}
$\nu_q^{\pm}(\xi^{*}) = s^{q}\nu_q^{\pm}(\xi)$ gives the column scaling; the
extra $s^{-1}$ in $\bvec^{*}$ is the chain rule $d/d(s\xi) = s^{-1}d/d\xi$.
\end{proof}

\subsection{Midpoint degeneracy, corrected}
\label{sec:midpoint}

\begin{theorem}[T5: double midpoint]
\label{thm:t5}
At $\aP = \aM = 1/2$, Proposition~\ref{prop:anchors} gives $p_i(1/2) = 1$
for all $i \ge 2$, hence every rung collapses:
$\varphi_i^{+} = \xi^{+} - \nup{1} =: \varphi^{+}$ and
$\varphi_i^{-} = -\xi^{-} + \num{1} =: \varphi^{-}$. Moreover $\E\xi = 0$
forces $\sigma_1 = 0$, so
\begin{equation}
\label{eq:midsum}
\xi = \xi^{+} - \xi^{-} = \varphi^{+} + \varphi^{-} .
\end{equation}
Therefore, for every $S \ge 2$,
\begin{equation}
\operatorname{span} z_S = \operatorname{span}\{\varphi^{+}, \varphi^{-}\},
\qquad \text{and under (A1)} \quad \rank \Fmat = 2 .
\end{equation}
\vtag{T5a, T5b}
\end{theorem}

\begin{proof}
The collapse is Proposition~\ref{prop:anchors}(1); for \eqref{eq:midsum},
$\E\xi = \nup{1} - \num{1} = \sigma_1 = 0$. Independence: if
$a\varphi^{+} + b\varphi^{-} = 0$ a.s., then on $\{\xi > 0\}$ this reads
$a\xi - a\nup{1} + b\num{1} = 0$ a.s.; by (A1), $\xi$ is non-constant there
with positive probability, so $a = 0$, and symmetrically $b = 0$.
\end{proof}

A historical remark is owed here. An earlier specification of this project
asserted the double-midpoint rank to be $2S-2$. That is false for every
$S > 2$; the two numbers coincide at $S = 2$ by accident, which is how the
error survived. Theorem~\ref{thm:t5} settles the point: the collapse is to
rank two \emph{independently of the ladder order}.

\begin{theorem}[T6: one-sided midpoint]
\label{thm:t6}
If $\aP = 1/2$ and $\aM \ne 1/2$ (both in $\Areg$), the right block
collapses to the single function $\varphi^{+}$ while the left block retains
$S-1$ pairwise distinct exponents (Proposition~\ref{prop:anchors}(3)), and
$\xi$ is not in the span of the collapsed set because $p_i(\aM) = 1$ would
force $\aM = 1/2$ (Proposition~\ref{prop:anchors}(2)). Hence the generic
rank is
\begin{equation}
\rank \Fmat = \underbrace{1}_{\text{right}} + \underbrace{1}_{\text{anchor}}
 + \underbrace{S-1}_{\text{left}} = S + 1 .
\end{equation}
\vtag{T6}
\end{theorem}

\begin{corollary}[T6$'$: the midpoint score is a two-slope linear score]
\label{cor:t6prime}
For a law with $\Prob(\xi = 0) = 0$, in the canonical two-column
midpoint basis $(\varphi^{+}, \varphi^{-})$ of Theorem~\ref{thm:t5},
$\bvec = (\Prob(\xi > 0), \Prob(\xi < 0))^{\top}$, and the optimal score
$\psi = h_{+}\xi^{+} - h_{-}\xi^{-} + \mathrm{const}$ is piecewise linear,
with slope $h_{+}$ on the right half-line and $h_{-}$ on the left. When
$h_{+}, h_{-} > 0$ it is, up to scale and location, an
asymmetric-least-squares (expectile) score in the sense of
\citet{expect_newey_powell_1987}, with asymmetry $h_{+}/(h_{+} + h_{-})$.
\vtag{T6b}
\end{corollary}

\begin{proof}
$\varphi^{+\prime} = \mathbf{1}\{\xi > 0\}$ and
$\varphi^{-\prime} = \mathbf{1}\{\xi < 0\}$ give $\bvec$;
$\psi = h_{+}\varphi^{+} + h_{-}\varphi^{-}$ has the stated slopes; and
$\tau x^{+} - (1-\tau)x^{-}$ with $\tau = h_{+}/(h_{+} + h_{-})$ is the
expectile score, rescaled by $h_{+} + h_{-}$.
\end{proof}

The sign condition restricts the class of laws. The slopes coincide under Gaussian noise (Theorem~\ref{thm:t7}), and they can have
opposite signs: for $\xi = sG$ with probability $1/4$ and $\xi = -sG/3$
with probability $3/4$, $G$ a $\mathrm{Gamma}(3,1)$ variable, one finds
$\bvec = (1/4, 3/4)^{\top}$ and $h \propto (-5, 27)^{\top}$ at every scale
$s$, a non-monotone score that is no expectile score.

So at the double midpoint the dictionary of \emph{any} order spans exactly
the two half-line ramp directions. On laws where both optimal slopes are
positive, their optimal combination is an expectile score: the expectile
appears in this family as the degenerate member, as it does in the
scoring-function literature \citep{score_ehm_gneiting_jordan_krueger_2016}.
The degeneracy is also the boundary of every closed form below, because
determinants vanish there. No ridge regularization may be used to hide it:
a ridge changes $h$, hence the score, hence the estimand and the
population $\gfac$ itself. The correct treatment near the midpoint is
the canonical reduced basis of Theorem~\ref{thm:t5}; at
$\aP = \aM = 1/2$ our code replaces the $(2S-1)$-vector \eqref{eq:dict}
by the two half-line columns $(\varphi^{+}, \varphi^{-})$, whose sum is
the anchor for centred residuals.

\subsection{Closed form for the minimal system}
\label{sec:cf1}

For $S = 2$ write $p_{\pm} = p_2(\alpha_{\pm}) = \tfrac12 +
\tfrac{\alpha_{\pm}}{2} + \alpha_{\pm}^2$ and
\begin{equation}
\begin{gathered}
u = \nup{1+p_{+}}, \qquad w = \num{1+p_{-}}, \qquad
m_{+} = \nup{p_{+}}, \qquad m_{-} = \num{p_{-}},\\
V_{+} = \nup{2p_{+}} - m_{+}^2, \qquad V_{-} = \num{2p_{-}} - m_{-}^2,
\qquad \beta_{+} = p_{+}\nup{p_{+}-1}, \qquad \beta_{-} = p_{-}\num{p_{-}-1}.
\end{gathered}
\end{equation}
The exact system is
\begin{equation}
\Fmat_2 = \begin{pmatrix} c_2 & u & w\\ u & V_{+} & m_{+}m_{-}\\
w & m_{+}m_{-} & V_{-} \end{pmatrix}, \qquad
\bvec_2 = \begin{pmatrix} 1\\ \beta_{+}\\ \beta_{-} \end{pmatrix},
\end{equation}
the off-diagonal $m_{+}m_{-}$ being the rank-one cross block of
Proposition~\ref{prop:crossblock}.

\begin{theorem}[CF-1: closed form for $S = 2$]
\label{thm:cf1}
Taking the anchor $\xi$ as the nested block in Theorem~\ref{thm:t3} and
setting
\begin{equation}
\begin{gathered}
s_{11} = V_{+} - u^2/c_2, \qquad s_{22} = V_{-} - w^2/c_2, \qquad
s_{12} = m_{+}m_{-} - uw/c_2,\\
D = s_{11}s_{22} - s_{12}^2, \qquad
\tilde b_{+} = \beta_{+} - u/c_2, \qquad \tilde b_{-} = \beta_{-} - w/c_2,
\end{gathered}
\end{equation}
we obtain, whenever $D > 0$ and $s_{11}, s_{22} > 0$,
\begin{equation}
\label{eq:cf1}
\kap_2 = \frac{1}{c_2}
 + \frac{s_{22}\tilde b_{+}^2 - 2 s_{12}\tilde b_{+}\tilde b_{-}
        + s_{11}\tilde b_{-}^2}{D},
\qquad
\gfac_{\mathrm{HL},2} = \Bigl( 1 + c_2\,
 \frac{s_{22}\tilde b_{+}^2 - 2 s_{12}\tilde b_{+}\tilde b_{-}
      + s_{11}\tilde b_{-}^2}{D} \Bigr)^{-1}.
\end{equation}
In particular $0 < \gfac \le 1$ automatically, with equality iff
$\tilde b = 0$. \vtag{CF1a, CF1b}
\end{theorem}

Four reductions anchor \eqref{eq:cf1} to known objects.
\begin{enumerate}
\item \emph{Symmetric diagonal $\to$ PATP.} With $p_{+} = p_{-} = p$ and
  $\nup{q} = \num{q}$, formula \eqref{eq:cf1} collapses to
  $\kap_2 = 1/c_2 + (p\nu_{p-1} - \nu_{1+p}/c_2)^2 /
  (\nu_{2p} - \nu_{1+p}^2/c_2)$, exactly the $S = 2$ closed form
  $g_2(\alpha)$ of \citet{kunch_patp_zabolotnii_2026}. \vtag{CF1c}
\item \emph{Gaussian $\to 1$.} Stein's identity gives
  $\nu_{1+p}^{\pm} = p\,c_2\,\nu_{p-1}^{\pm}$, so
  $\tilde b_{+} = \tilde b_{-} = 0$ and $\gfac = 1$, consistent with
  Theorem~\ref{thm:t7}. \vtag{CF1e}
\item \emph{Double midpoint $\to$ expectile.} Corollary~\ref{cor:t6prime};
  the closed form itself is not used there because $D = 0$, the boundary
  of \eqref{eq:cf1}.
\item \emph{Classical PMM2 anchor.} For the integer-power dictionary
  $(\xi, \xi^2 - c_2)$, the same Schur form gives (in standardized
  cumulants) $\gfac = 1 - c_3^2/(2 + c_4)$, the classical variance-reduction
  coefficient of Kunchenko's second-order polynomial maximization method.
  \vtag{CF1d}
\end{enumerate}

Reduction (4) is the strongest sanity anchor: it shows that the Schur
shape $\gfac = (1 + c_2\,\tilde\bvec^{\top}\Sigma^{-1}\tilde\bvec)^{-1}$
generalizes the known coefficient.

\begin{figure}[t]
\centering
\includegraphics[width=\textwidth]{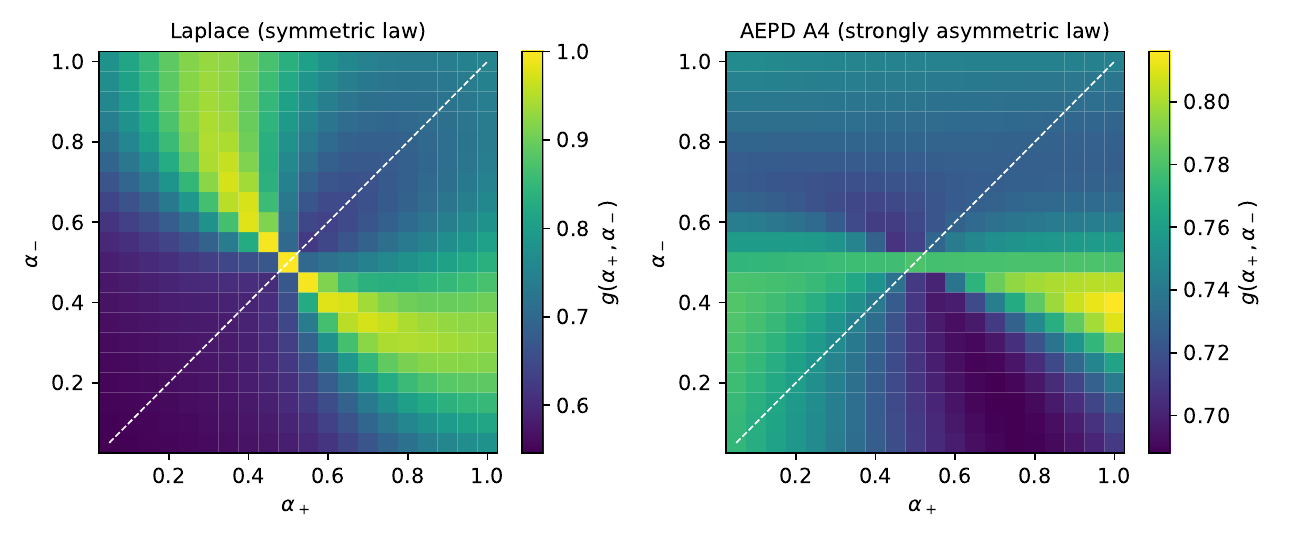}
\caption{Oracle variance factor $\gfac(\aP,\aM)$ for the $S=2$ dictionary,
computed by population quadrature (archived oracle sweep). Left: a
symmetric law (standardized Laplace); the surface is symmetric about the
diagonal (dashed), on which Theorem~\ref{thm:t4} makes the two-sided
extension exactly neutral. Right: the strongly asymmetric AEPD cell A4 of
the frozen panel; the relief is two-sided. Under Gaussian noise
(not shown) the same sweep is flat at $\gfac \equiv 1$ to $10^{-9}$,
verifying Theorem~\ref{thm:t7}.}
\label{fig:surface}
\end{figure}

Figure~\ref{fig:surface} shows the resulting oracle surface
$\gfac(\aP,\aM)$ on the archived $S = 2$ sweep for a symmetric law and for
the most asymmetric law of the frozen panel of
Section~\ref{sec:montecarlo}.

\section{Regularity: the exact domain and the usable domain}
\label{sec:regularity}

\subsection{Moment conditions at three levels}
\label{sec:momentconditions}

Three progressively stronger conditions must be kept apart, because they
license different claims.

\emph{Population existence.} If the density of $\xi$ is positive and
bounded near zero, the derivative moment $\nu_{p-1}^{\pm}$ exists for every
$p > 0$, and the entries of $\Fmat$ require one-sided moments up to the
orders $2p_{\max}$, $1 + p_{\max}$, $2$ of assumption (A3). This is all
that the oracle theory of Sections~\ref{sec:structure}
and~\ref{sec:asymptotics} needs.

\emph{Root-$N$ estimation of the sensitivity.} The plug-in estimator of
$\nu_{p-1}^{\pm}$ averages $|\xi|^{p-1}$ over a half-line; for its variance
to be finite one needs $\E|\xi|^{2(p-1)} < \infty$, which for a density
positive near zero forces
\begin{equation}
\label{eq:half}
p > \tfrac{1}{2}.
\end{equation}
Population existence and root-$N$ regularity of the plug-in are therefore
\emph{different} conditions, separated by the whole interval
$p \in (0, 1/2]$.

\emph{Root-$N$ estimation of $\Fmat$.} A sufficient condition for a joint
CLT of the plug-in Gram entries is $\E|\xi|^{r} < \infty$ with
$r \ge \max\{4p_{\max},\, 2 + 2p_{\max},\, 4\}$; this is sufficient, not
minimal.

\subsection{The exact regular domain}

Condition \eqref{eq:half} applied to every rung defines the regular control
set $\Areg = \{\alpha \in [0,1] : \min_{2 \le i \le S} p_i(\alpha) > 1/2\}$,
and it has a closed form.

\begin{proposition}[exact regular control domain]
\label{prop:regdomain}
For $i \ge 2$ and $\alpha \in [0,1]$,
\begin{equation}
p_i(\alpha) > \tfrac{1}{2} \iff \alpha > t_i := \frac{i-2}{2(i-1)} .
\end{equation}
The thresholds $t_i$ strictly increase in $i$, so the binding rung of a
ladder of order $S$ is $i = S$ and
\begin{equation}
\label{eq:regdomain}
\Areg = \Bigl( \frac{S-2}{2(S-1)},\; 1 \Bigr].
\end{equation}
\vtag{P2, P2b, P3, P6}
\end{proposition}

\begin{proof}
From \eqref{eq:mapi}, $p_i(\alpha) = 1/2$ is equivalent, with
$k = i - 1 \ge 1$, to $4k^2\alpha^2 - 2k(k-2)\alpha + (1-k) = 0$, whose
discriminant $4k^2(k-2)^2 + 16k^2(k-1) = 4k^4$ is a perfect square. The
roots are $\alpha = [(k-2) \pm k]/(4k)$, i.e.\ $(k-1)/(2k) = t_i$ and
$-1/(2k) < 0$. The leading coefficient of $p_i$ is positive, so $p_i$
exceeds $1/2$ exactly outside the root interval; on $[0,1]$ only the upper
root matters. Monotonicity: $\frac{d}{di}\,\frac{i-2}{i-1} = (i-1)^{-2}>0$.
\end{proof}

The floors are $t_S = 0, \tfrac14, \tfrac13, \tfrac38, \tfrac25, \dots$ for
$S = 2, 3, 4, 5, 6$, increasing to $1/2$ but never attaining it: the formal
regular domain always contains $(1/2, 1]$ and \emph{never empties}. The
usable domain, treated next, does.

\subsection{The conditioning ceiling: formal regularity is not usability}
\label{sec:ceiling}

Proposition~\ref{prop:regdomain} is about moment existence, and it never
runs out. Numerical usability does. The dictionary is squeezed from both
ends of the control interval: just above the floor $t_S$ all rungs are
nearly collinear, since they collide at $\alpha = 1/2$
(Proposition~\ref{prop:anchors}(3)); and at $\alpha = 1$ the exponents are
$1, \dots, S$, the classical integer-power basis, whose Gram matrix
behaves like a Hilbert matrix. Between these two ends there remains a
window that narrows with the order and empties. For the standardized
Laplace law, at the usability threshold $\cond(\Fmat) < 10^{6}$:
\begin{center}
\small
\setlength{\tabcolsep}{4.5pt}
\begin{tabular}{lrrrrrrr}
\toprule
$S$ & 2 & 3 & 4 & 5 & 6 & 7 & 8\\
\midrule
$\cond(\Fmat)$ at the best control $\alpha = 1$ &
 $1.4\mathrm{e}{+}1$ & $1.5\mathrm{e}{+}2$ & $1.5\mathrm{e}{+}3$ &
 $1.4\mathrm{e}{+}4$ & $1.3\mathrm{e}{+}5$ & $1.2\mathrm{e}{+}6$ &
 $1.0\mathrm{e}{+}7$\\
usable window width & 0.498 & 0.438 & 0.324 & 0.208 & 0.098 &
 \textbf{0} & \textbf{0}\\
\bottomrule
\end{tabular}
\end{center}
Conditioning worsens by roughly an order of magnitude per rung, and at
$S = 7$ no control makes the ladder usable in double precision.
\vtag{W1a, W1b}

\begin{figure}[t]
\centering
\includegraphics[width=\textwidth]{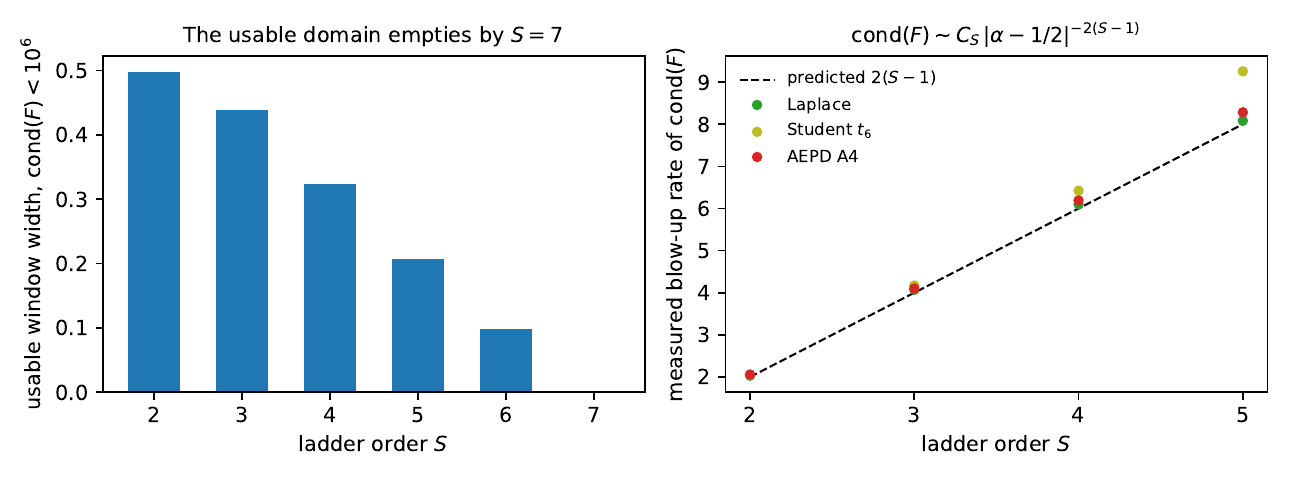}
\caption{The conditioning ceiling (W1). Left: width of the usable control
window ($\cond(\Fmat) < 10^{6}$, standardized Laplace) as a function of the
ladder order $S$; the window empties at $S = 7$. Right: measured blow-up exponent of
$\cond(\Fmat)$ as $\alpha \to 1/2$ against the predicted rate $2(S-1)$ of
\eqref{eq:condrate}.}
\label{fig:conditioning}
\end{figure}

The blow-up toward the midpoint has a measured rate,
\begin{equation}
\label{eq:condrate}
\cond(\Fmat) \sim C_S\, \bigl|\alpha - \tfrac12\bigr|^{-2(S-1)},
\end{equation}
matching the predicted exponent $2(S-1)$ on three test laws
(Figure~\ref{fig:conditioning}, right panel; measured slopes within a few
percent of prediction for $S = 2,\dots,5$). The prediction comes from the
collision structure of Proposition~\ref{prop:anchors}: near $\alpha = 1/2$
the $S-1$ rungs differ only at order $|\alpha - 1/2|$, so the Gram matrix
approaches a rank-deficient limit along a curve whose smallest eigenvalue
scales as the square of an $(S-1)$-fold confluence.

The ceiling binds the rest of the paper.
\begin{enumerate}
\item Every ``for every $S \ge 2$'' in Sections~\ref{sec:structure}
  and~\ref{sec:asymptotics} is algebraically unrestricted and numerically
  capped at $S \le 6$, comfortably $S \le 4$.
\item No variance factor obtained at $\cond(\Fmat) > 10^{6}$ is quoted as a
  gain anywhere in this paper.
\item The lower edge of any control grid is never extended toward $1/2$ in
  pursuit of adaptivity: the midpoint combines the exact degeneracy of
  Theorem~\ref{thm:t5} with the worst conditioning of \eqref{eq:condrate}.
  And no ridge term may be introduced to mask either phenomenon, since it
  changes the score and hence the estimand (Section~\ref{sec:midpoint}).
\end{enumerate}
\section{Fixed-control asymptotics and the exact price of the plug-in}
\label{sec:asymptotics}

\subsection{Model and estimating equation}

Consider $y_t = r_t(\theta_0) + \xi_t$ with $\xi_t$ i.i.d.\ satisfying
(A0)--(A3), gradient $d_t(\theta) = \partial r_t/\partial\theta$, and
$Q_N = N^{-1}\sum_t d_t d_t^{\top} \to Q \succ 0$. The controls are fixed
and regular, so $\psi = h^{\top}z$ is a \emph{fixed} function, and the
estimating equation is
\begin{equation}
\label{eq:ee}
\Psi_N(\theta) = \sum_{t=1}^{N} d_t(\theta)\,
 \psi\bigl(y_t - r_t(\theta)\bigr) = 0 .
\end{equation}
The \emph{primary harness} used throughout the experimental sections is
simple linear regression $y_t = \beta_0 + \beta_1 x_t + \xi_t$ on a
deterministic design with $N^{-1}\sum_t x_t = 0$,
$N^{-1}\sum_t x_t^2 = 1$ and the Noether condition
$\max_t x_t^2/N \to 0$, so $Q_N = I_2$, no single observation keeps a
non-vanishing share of the slope information, and the slope-variance ratio
against OLS estimates the population $\gfac$ directly, with no signal
geometry in between. (The standardized equispaced grid of
Section~\ref{sec:montecarlo} satisfies all three.)

\begin{theorem}[T9: consistency]
\label{thm:t9}
$\E\psi(\xi) = 0$ because every column of $z$ is centred, so \eqref{eq:ee}
is an unbiased estimating equation at $\theta_0$. Under (A0)--(A3),
identifiability of $r_t(\cdot)$, continuous differentiability of
$\theta \mapsto N^{-1}\E\Psi_N(\theta)$ near $\theta_0$ with derivatives
equicontinuous in $N$, a uniform LLN for the score, and $Q \succ 0$, there
exists a sequence of roots
$\hat\theta_N$ of \eqref{eq:ee} with $\hat\theta_N \to_p \theta_0$.
\vtag{T9a}
\end{theorem}

\begin{theorem}[T10: oracle asymptotic normality]
\label{thm:t10}
For fixed regular controls, under the conditions of
Theorem~\ref{thm:t9}, a CLT for
$N^{-1/2}\sum_t d_t \psi(\xi_t)$, and stochastic equicontinuity at
$\theta_0$ of the centred process
$\theta \mapsto N^{-1/2}(\Psi_N(\theta) - \E\Psi_N(\theta))$
\citep{gmm_newey_mcfadden_1994}, every consistent root
satisfies
\begin{equation}
\sqrt{N}\,(\hat\theta_{\mathrm{or}} - \theta_0)
 \;\Rightarrow\; N\!\Bigl(0, \tfrac{1}{\kap}\,Q^{-1}\Bigr),
\end{equation}
by the self-duality \eqref{eq:selfdual}: the sandwich
$A^{-1}BA^{-1}$ collapses because $\E[\psi^2] = \E[\psi'] = \kap$. The
variance factor relative to least squares is $\gfac = 1/(c_2\kap)$.
\vtag{T10}
\end{theorem}

\subsection{Identification: exactly how far uniqueness reaches}

Global uniqueness of the root would be convenient, and it is \emph{false}.

\begin{theorem}[T9$'$: identification radius]
\label{thm:t9prime}
Write $\lambda(u) = \E[\psi(\xi - u)]$, so $\lambda(0) = 0$ and
$\lambda'(0) = -\kap < 0$. Consider
\begin{equation}
\text{(SC1)}\;\; h \ge 0 \text{ componentwise}
 \;\Rightarrow\; \psi \text{ nondecreasing};
\qquad
\text{(SC2)}\;\; u\,\lambda(u) < 0 \text{ for all } u \ne 0 .
\end{equation}
SC2 implies global uniqueness for a linear regression function on any
full-rank fixed design; SC1 implies SC2. On the frozen panel of
Section~\ref{sec:montecarlo}, at population-selected controls, \emph{both
fail}: the optimal weights are not sign-constant (minimum weight $-3.41$),
and $\lambda$ turns around at a finite displacement. Two distinct
mechanisms occur and must not be conflated: a negative weight on a
half-line rung with exponent above one, growing superlinearly against the
anchor (cells A2, A3); and a negative weight on the \emph{linear column
itself}, with both half-line weights positive and the binding exponent
below one, so the divergence is linear (cell A4, which sets the panel
minimum). The smallest displacement $u^{*}$ at which SC2 breaks, scanned
over $u \in [0.05, 12]$ standardized units at the population-selected
controls, is
\begin{center}
\begin{tabular}{lccccc}
\toprule
cell & A0 & A1 & A2 & A3 & A4\\
\midrule
$u^{*}$ & $>12$ & $>12$ & $8.70$ & $5.35$ & $5.20$\\
\bottomrule
\end{tabular}
\end{center}
where $>12$ records no violation inside the scanned range, not an analytic
infinity. \vtag{T9b, T9c}
\end{theorem}

Two caveats are part of the claim. First, $u^{*}$ is control-dependent:
sweeping the whole admissible control grid rather than the selected pair
lowers the minimum to $4.37$, so any quoted radius must carry its controls.
Second, these are population quantities; transporting the radius to the
feasible estimator is a level crossing not performed here. What the oracle
radius does support is a design decision: the estimator is kept a
\emph{one-step update from a $\sqrt{N}$-consistent start} (OLS), never a
global search over $\theta$.

\subsection{The feasible one-step and its exact nuisance geometry}

The implemented feasible estimator is a one-step update from OLS:
\begin{equation}
\label{eq:onestep}
\hat\beta = \tilde\beta + (X^{\top}X)^{-1} X^{\top}\hat\psi / \hat\kap,
\end{equation}
where $\tilde\beta$ is OLS, $\tilde\xi_t = y_t - w_t^{\top}\tilde\beta$ are
its residuals, $\hat\psi_t = \hat h^{\top}(z_{\mathrm{raw}}(\tilde\xi_t) -
\hat m)$, and $\hat m = N^{-1}\sum_s z_{\mathrm{raw}}(\tilde\xi_s)$ are
\emph{same-sample} centring moments. All one-sided moments, $\hat F$,
$\hat b$, $\hat h$, $\hat\kap$ are plug-ins from the same residuals: a
two-step M-estimator, not an oracle with numbers substituted. Our code
computes these moments after recentring the residuals to sample mean zero;
on every design with an intercept the OLS residuals already have mean zero,
so this is \eqref{eq:onestep} exactly, and the distinction matters only
off intercept designs (Remark~\ref{conj:cgen}).

\begin{lemma}[exact sample degeneracy of the intercept]
\label{lem:intercept}
Because each column of $\hat z$ is centred on the same sample,
$\sum_t \hat\psi_t = 0$ identically, for every $N$ and every realisation.
In a design $X = [\mathbf{1}, W]$ with an intercept, the one-step update
leaves the fitted value at the design mean unchanged,
$\hat\beta_0 + \bar w^{\top}\hat\beta_W = \tilde\beta_0 +
\bar w^{\top}\tilde\beta_W$ with $\bar w = N^{-1}\sum_t w_t$; if the
regressors are sample-centred ($\bar w = 0$, as in the primary harness),
then $\hat\beta_0 = \tilde\beta_0$ \emph{exactly}.
\end{lemma}

\begin{proof}
$\sum_t \hat\psi_t = \hat h^{\top}\sum_t(z_{\mathrm{raw}}(\tilde\xi_t) -
\hat m) = 0$ by the definition of $\hat m$. With $c = (1, \bar w^{\top})^{\top}$,
$X^{\top}X\,e_1 = X^{\top}\mathbf{1} = N c$, so
$c^{\top}(X^{\top}X)^{-1} = e_1^{\top}/N$ and, by \eqref{eq:onestep},
$c^{\top}(\hat\beta - \tilde\beta) = e_1^{\top}X^{\top}\hat\psi/(N\hat\kap)
= \sum_t\hat\psi_t/(N\hat\kap) = 0$.
\end{proof}

On an uncentred design the intercept itself does move, by
$-\bar w^{\top}(\hat\beta_W - \tilde\beta_W) = O_p(N^{-1/2})$; what is
frozen is the intercept of the centred reparametrization.

This is an algebraic identity of the same-sample construction, not an
asymptotic statement. Its consequence for the paper: the \emph{slope} is
the estimand that carries the efficiency claim, and the intercept is
reported without one. Switching to a no-intercept regression would hide
the identity without removing it.

The rank-one structure that follows is the classical two-step mechanism for
a nuisance parameter that is not orthogonal to the estimating equation
\citep{gmm_newey_mcfadden_1994}. For stochastic-polynomial dictionaries it
is proved in general form, under its own regularity conditions, as
Theorem~1 of \citet{kunch_rankone_zabolotnii_2026}. That proof uses three
facts about the dictionary: its first column is $\xi$ itself, and the
optimal score satisfies $\Var\psi = \kap$ and $\Cov(\psi, \xi) = 1$. All
three hold for the half-line dictionary (Section~\ref{sec:dictionary}). We
therefore state the specialization as a corollary and keep as our own only
what is specific to the primary harness: the exact slope equivalence and
the exact intercept price.

\begin{corollary}[T11: Neyman orthogonality and the rank-one nuisance
channel; \citealp{kunch_rankone_zabolotnii_2026}, Theorem~1]
\label{thm:t11}
Write the estimating function as $G(\theta, h, m) = N^{-1}\sum_t d_t \cdot
h^{\top}(z_{\mathrm{raw}}(\xi_t(\theta)) - m)$. At the truth,
\begin{equation}
\frac{\partial\,\E G}{\partial h}
 = \Bigl(N^{-1}\sum_t d_t\Bigr)\E[z_{\mathrm{raw}}(\xi) - m_0]^{\top} = 0,
\qquad
\frac{\partial\,\E G}{\partial m} = -\bar d_N h^{\top},
\end{equation}
where $\bar d_N = N^{-1}\sum_t d_t$. Hence (i) the weight vector
$h$---and with it $\hat F$, $\hat b$, the whole normal system---is
Neyman-orthogonal: estimating it has no first-order effect; and (ii) the
centring moments are not orthogonal, but they enter only through
$\bar d$, so the nuisance channel has rank at most one, in the single
direction $Q^{-1}\bar d$. \vtag{T11a, T11b}
\end{corollary}

\begin{corollary}[T11$'$: exact oracle equivalence of the slope]
\label{cor:t11prime}
In the primary harness ($\sum_t x_t = 0$, $Q_N = I_2$,
$\bar d_N = (1,0)^{\top}$, $\max_t x_t^2/N \to 0$), with consistent
plug-ins $\hat h$, $\hat m$, $\hat\kap$,
\begin{equation}
\sqrt{N}(\hat\beta_1 - \beta_1)
 = \kap^{-1} N^{-1/2}\textstyle\sum_t x_t \psi_0(\xi_t) + o_p(1)
 \;\Rightarrow\; N(0, 1/\kap),
\end{equation}
i.e.\ the feasible one-step slope is first-order equivalent to the oracle,
and its OLS variance ratio is exactly $\gfac$.
\end{corollary}

\begin{proof}
Since $\sum_t x_t = 0$, the centring moment cancels from the slope
equation, so $\sum_t x_t\hat\psi_t = \hat h^{\top}\sum_t x_t
z_{\mathrm{raw}}(\tilde\xi_t)$. Expand
$z_{\mathrm{raw}}(\tilde\xi_t) = z_{\mathrm{raw}}(\xi_t) -
z_{\mathrm{raw}}'(\xi_t)\,w_t^{\top}\Delta + O(\|\Delta\|^2)$ with
$\Delta = \tilde\beta - \beta_0$: the $\Delta_0$ term carries
$N^{-1/2}\sum_t x_t z_{\mathrm{raw}}'(\xi_t) = O_p(1)$ times
$\Delta_0 = O_p(N^{-1/2})$, hence is $o_p(1)$; the $\Delta_1$ term equals
$-\sqrt{N}\Delta_1 \bvec + o_p(1)$ because
$N^{-1}\sum_t x_t^2 z_{\mathrm{raw}}'(\xi_t) \to_p \bvec$, a weighted law
of large numbers with weights $x_t^2/N$ whose maximum vanishes by the
Noether condition; the same condition gives
$\max_t |x_t\Delta_1| = o_p(1)$, so the remainder is uniformly small, and
the Lindeberg CLT for $N^{-1/2}\sum_t x_t\psi_0(\xi_t)$. Replacing
$\hat h$ by $h_0$ costs $(\hat h - h_0)^{\top}O_p(1) = o_p(1)$---exactly
the orthogonality of Corollary~\ref{thm:t11}. Assembling,
$\sqrt{N}(\hat\beta_1 - \beta_1) = \sqrt{N}\Delta_1 + \kap^{-1}[
N^{-1/2}\sum_t x_t\psi_0(\xi_t) - \sqrt{N}\Delta_1\kap] + o_p(1)$, and the
$\sqrt{N}\Delta_1$ terms cancel identically; $\Var(\psi_0) = \kap$
finishes.
\end{proof}

\begin{theorem}[T11$'''$: general influence function of the one-step]
\label{thm:t11general}
Without assuming the primary design: for the one-step
\eqref{eq:onestep} on a linear model with a general design $d_t$, with
$Q_N \to Q \succ 0$, $\bar d = \lim N^{-1}\sum_t d_t$,
$\max_t\|d_t\|^2/N \to 0$, consistent plug-ins $\hat h$, $\hat\kap$, and
$\tilde\Delta = \tilde\theta - \theta_0 = O_p(N^{-1/2})$ the error of the
OLS start,
\begin{equation}
\label{eq:influence}
\sqrt{N}(\hat\theta - \theta_0)
 = \kap^{-1}Q^{-1}\, N^{-1/2}\!\sum_t (d_t - \bar d)\,\psi_0(\xi_t)
 \;+\; Q^{-1}\bar d\,\bar d^{\top}\sqrt{N}\tilde\Delta \;+\; o_p(1).
\end{equation}
Same-sample nuisance centring \emph{demeans the gradient}: all of the
nuisance cost lives in the single direction $Q^{-1}\bar d$.
\end{theorem}

\begin{lemma}[the design constant is bounded]
\label{lem:q}
Let $q = \bar d^{\top}Q^{-1}\bar d$. Then $0 \le q \le 1$, and $q = 1$
whenever the design contains an intercept column. \vtag{L10.2a, L10.2b}
\end{lemma}

\begin{proof}
Let $D$ be $d_T$ with $T$ uniform on $\{1,\dots,N\}$, so $Q = \E[DD^{\top}]$
and $\bar d = \E[D]$. Cauchy--Schwarz gives
$(a^{\top}\bar d)^2 \le a^{\top}Qa$; taking $a = Q^{-1}\bar d$ yields
$q^2 \le q$. If some column of the design is constant $\equiv 1$, then
$a = e_j$ has $a^{\top}D \equiv 1$ a.s., and solving $Qa = \bar d$ returns
exactly that $a$, so $q = \bar d^{\top}a = 1$.
\end{proof}

\begin{corollary}[T11$''$: the intercept price, exactly]
\label{cor:price}
In any design whose first column is an intercept, with
$\Sigma_{\mathrm{or}} = \kap^{-1}Q^{-1}$ the oracle covariance,
\begin{equation}
\label{eq:rankone}
\Sigma_{\mathrm{feas}} - \Sigma_{\mathrm{or}}
 = c_2(1 - \gfac)\; e_1 e_1^{\top},
\qquad C = c_2(1-\gfac) \ge 0 .
\end{equation}
The oracle-to-feasible covariance penalty is thus derived, nonnegative,
and of rank one whenever $\gfac < 1$ (it vanishes at $\gfac = 1$). In the
primary harness ($Q = I_2$) it reads $N\Var(\hat\beta_0) \to c_2$
against the oracle's $c_2\gfac$, as it must, since there
$\hat\beta_0 = \tilde\beta_0$ by Lemma~\ref{lem:intercept}.
\end{corollary}

\begin{proof}
The proof of Lemma~\ref{lem:q} gives $Q^{-1}\bar d = e_1$. The OLS
residuals sum to zero, so $\bar d_N^{\top}\sqrt{N}\tilde\Delta =
N^{-1/2}\sum_t \xi_t$, and the second term of \eqref{eq:influence} is
$e_1 N^{-1/2}\sum_t\xi_t + o_p(1)$, with variance $c_2 e_1e_1^{\top}$. The
first term has covariance
$\kap^{-1}Q^{-1}(Q - \bar d\bar d^{\top})Q^{-1} = \kap^{-1}(Q^{-1} -
e_1e_1^{\top})$, and the cross-covariance is
$\kap^{-1}Q^{-1}N^{-1}\sum_t(d_t - \bar d_N)\Cov(\psi_0, \xi)e_1^{\top}
+ o(1) = o(1)$. Adding, $\Sigma_{\mathrm{feas}} = \kap^{-1}Q^{-1} +
(c_2 - \kap^{-1})e_1e_1^{\top}$, and $\kap^{-1} = c_2\gfac$.
\end{proof}

\begin{remark}[the constant off intercept designs depends on the centring
convention]
\label{conj:cgen}
Without an intercept ($q < 1$) the OLS residuals no longer have sample
mean zero, and the scalar in front of $M = Q^{-1}\bar d\bar d^{\top}Q^{-1}$
depends on where the centring moments and the score are evaluated. When
both are evaluated at the same residuals, as in \eqref{eq:onestep},
assembling the two terms of \eqref{eq:influence} with
$\Var\psi_0 = \kap$ and $\Cov(\psi_0, \xi) = 1$ gives
$\Sigma_{\mathrm{feas}} - \Sigma_{\mathrm{or}} = c_2[\,\gfac + q(1 -
2\gfac)\,]\,M$. Our implementation computes the moments from residuals
recentred to sample mean zero but applies the score to the residuals
themselves; for that convention Theorem~1 of
\citet{kunch_rankone_zabolotnii_2026} gives $c_2(1 - \gfac)\,M$. A
no-intercept check on the half-line dictionary itself separates the two
($d_t = (x_t, x_t^2)$, cell A2L, $q = 5/9$, $\gfac = 0.664$, $N = 3000$,
$20\,000$ replications, standard error $0.005$). For the implemented
convention the second diagonal entry is $0.470$, against $0.472$ from
$c_2(1-\gfac)$ and $0.517$ from the same-residual formula; with score and
moments both evaluated at the recentred residuals it is $0.517$, against
$0.517$. Both constants are therefore correct, each for its own estimator,
and the excess lives in the $Q^{-1}\bar d$ direction in both, as
Theorem~\ref{thm:t11general} states. With an intercept the two conventions
coincide and both constants reduce to \eqref{eq:rankone}, so nothing else
quoted in this paper depends on the choice.
\end{remark}

\begin{remark}[cross-fitting does not help at first order]
\label{rem:crossfit}
For $K$-fold cross-fitted centring moments, the aggregated pilot term
equals the same-sample one exactly: each observation is excluded from one
fold and enters the other $K-1$, and the fold weights cancel that
multiplicity. Cross-fitting removes own-observation bias but not the
leading variance term; only a genuinely independent pilot, or a design
with $\bar d = 0$, removes it. This is a testable prediction. Our
cross-fit and external-pilot implementations estimate the whole normal
system ($\hat m$, $\hat F$, $\hat b$, $\hat h$, $\hat\kap$) on the held-out
data, not only $\hat m$; by the Neyman orthogonality of $h$
(Corollary~\ref{thm:t11}) only the $m$-channel enters at first order, so
the prediction is unchanged. The coverage study of
Section~\ref{sec:montecarlo} confirms it for cross-fitting.
\end{remark}

\subsection{Variance estimation and two falsifiable predictions}

\begin{proposition}[T12: consistent slope sandwich]
\label{prop:t12}
Under the assumptions of Corollary~\ref{cor:t11prime}, the empirical
sandwich $\hat\Sigma = \hat A^{-1}\hat B\hat A^{-1}$ with
$\hat A = \hat\kap\,Q_N$, $\hat B = N^{-1}\sum_t d_t d_t^{\top}\hat\psi_t^2$
is consistent for the slope:
$\widehat{\Avar}(\sqrt{N}\hat\beta_1) \to_p 1/\kap$.
\end{proposition}

\begin{proof}
\emph{Weighted LLN.} If $U_t$ are i.i.d.\ with $\E|U_1| < \infty$ and
$a_t \ge 0$, $\sum_t a_t = 1$, $\max_t a_t \to 0$, then
$\sum_t a_tU_t \to_p \E U_1$: truncating at $K$, the truncated sum has
variance at most $K^2\max_t a_t \to 0$, and the remainder has mean
absolute value at most $\E|U_1|\mathbf{1}\{|U_1| > K\}$, which is small
for large $K$. This is the law used, with $a_t = x_t^2/N$, in the proof
of Corollary~\ref{cor:t11prime}.

\emph{The slope entry.} With $Q_N = I_2$ it is $\hat B_{22}/\hat\kap^2$,
where $\hat B_{22} = \sum_t a_t\hat\psi_t^2$ and $\hat\kap \to_p \kap$.
Write $\hat\psi_t - \psi_0(\xi_t) = (\hat h - h_0)^{\top}
(z_{\mathrm{raw}}(\tilde\xi_t) - \hat m) + h_0^{\top}(z_{\mathrm{raw}}
(\tilde\xi_t) - z_{\mathrm{raw}}(\xi_t)) - h_0^{\top}(\hat m - m_0)$.
The first and third terms have $a$-weighted mean square
$o_p(1)\cdot O_p(1)$ and $o_p(1)$, by consistency of $\hat h$ and
$\hat m$ and the weighted LLN applied to $\|z_{\mathrm{raw}}(\xi_t)\|^2$.
For the middle term, set $\delta_t = \tilde\xi_t - \xi_t =
-w_t^{\top}(\tilde\beta - \beta)$. Then
$\max_t|\delta_t| \le |\tilde\beta_0 - \beta_0| + \max_t|x_t|\,
|\tilde\beta_1 - \beta_1| = o_p(1)$ under the Noether condition. Every
column is a half-line power with exponent $p \in (1/2, p_{\max}]$, and on
$|\delta| \le 1$ such a power satisfies
$|(u+\delta)_{\pm}^{p} - u_{\pm}^{p}| \le C|\delta|^{1/2}
(1 + |u|)^{(p_{\max}-1)^{+}}$: H\"older for $p \le 1$, the mean-value
theorem for $p > 1$. So the middle term's weighted mean square is at most
$C\max_t|\delta_t|\sum_t a_t(1 + |\xi_t|)^{2(p_{\max}-1)^{+}} =
o_p(1)\,O_p(1)$, by (A3) and the weighted LLN. By Minkowski's inequality,
$\hat B_{22}$ and $\sum_t a_t\psi_0(\xi_t)^2$ therefore have the same
limit, $\E\psi_0^2 = \kap$ by the weighted LLN, and the slope entry
converges to $\kap/\kap^2 = 1/\kap$.
\end{proof}

\begin{proposition}[P-COV: predicted intercept under-coverage]
\label{prop:pcov}
In the primary harness, the same sandwich applied to the intercept is
inconsistent by the factor $\gfac$: it reports $c_2\gfac$ where the true
variance is $c_2$
(Corollary~\ref{cor:price}). Nominal $1-a$ intervals for $\beta_0$
therefore have asymptotic coverage
\begin{equation}
\label{eq:pcov}
\operatorname{cov}(\beta_0) = 2\,\Phi\bigl(z_{1-a/2}\sqrt{\gfac}\bigr) - 1
\;<\; 1 - a,
\end{equation}
whenever $\gfac < 1$, while slope coverage is nominal. For
$\gfac = 0.664$ (cell A2L) this predicts
$\approx 0.820$ at $90\%$ nominal and $\approx 0.890$ at $95\%$. Observing nominal coverage for \emph{both}
parameters would falsify Lemma~\ref{lem:intercept} or the implementation.
Section~\ref{sec:montecarlo} confirms the prediction.
\end{proposition}

\begin{theorem}[T13: the pilot-ratio law for the intercept]
\label{thm:t13}
Let the centring moments come from an independent pilot of size $\rho N$,
itself reduced to residuals by the same kind of preliminary fit (the
remaining plug-ins may come from the pilot too: $h$ is Neyman-orthogonal).
Then in the primary design
\begin{equation}
\label{eq:pilot}
N\,\Var(\hat\beta_0) = c_2 - c_2(1 - \gfac)\Bigl(1 - \frac{1}{\rho}\Bigr).
\end{equation}
\end{theorem}

\begin{proof}
With $Q = I_2$, $\bar d = e_1$, the intercept update is
$\sqrt N(\hat\beta_0 - \beta_0) = \sqrt N\tilde\Delta_0 + \kap^{-1}[
\sqrt N\bar\psi_0 - \kap\sqrt N\tilde\Delta_0 -
h_0^{\top}\sqrt N(\hat m_p - m_0)]$. The pilot term does \emph{not} have
variance $\kap$: because $\hat m_p$ is built from pilot residuals, it
carries the same demeaning as the main sample, so
$\Var(h_0^{\top}\sqrt N(\hat m_p - m_0)) = (\kap^2 c_2 - \kap)/\rho$.
Using $\Var(\sqrt N\bar\psi_0) = \kap$,
$\Var(\sqrt N\tilde\Delta_0) = c_2$, $\Cov(\psi_0(\xi), \xi) = 1$:
$\Var(\text{correction}) = (c_2 - 1/\kap)(1 + 1/\rho)$ and
$\Cov(\sqrt N\tilde\Delta_0, \text{correction}) = -(c_2 - 1/\kap)$;
summing gives $c_2 + (c_2 - 1/\kap)(1/\rho - 1)$, which is
\eqref{eq:pilot} since $1/\kap = c_2\gfac$.
\end{proof}

At $\rho = 1$ the law returns exactly $c_2$: an equal-sized external
pilot buys \emph{nothing} for the intercept, and the
same-sample scheme is the $\rho = 1$ case, which is why
Lemma~\ref{lem:intercept} and \eqref{eq:pilot} agree. As
$\rho \to \infty$ it returns the oracle $c_2\gfac$. An external pilot
helps the intercept only if it is \emph{larger} than the estimation
sample. The law is verified directly at $N = 4000$ on the sharpest panel
cell ($\gfac = 0.664$, $3000$ replications): predicted $N\Var(\hat\beta_0) =
1.000/0.832/0.748/0.685$ against empirical $1.026/0.823/0.781/0.702$ at
$\rho = 1/2/4/16$ (standard errors about $0.02$), while the same-sample and cross-fitted regimes stay at
$1.02$--$1.03$ for every $\rho$. This supersedes the naive guess that an independent
pilot contributes variance $\kap/\rho$, which ignores the pilot's own
residual demeaning and predicts nearly twice the truth at $\rho = 1$. The
same residual demeaning is what separates the two centring conventions of
Remark~\ref{conj:cgen}.
\section{The split point and the role of the ladder}
\label{sec:kink}

The dictionary \eqref{eq:dict} splits the residual at zero, but one may
split at any point $k$, replacing $\xi^{\pm}$ by $(\xi - k)^{\pm}$ while
keeping the linear anchor centred. This section asks, at the population
level, what the split point is worth, what it costs to choose it, and how
the ladder order $S$ affects either. As an efficiency device the half-line
ladder is weak. It is, however, what makes the choice of split point a
well-posed problem. Everything in this section is oracle-level (population
quadrature); the feasible consequences are taken up in
Section~\ref{sec:montecarlo}.

Throughout, the test bed is the frozen panel of nine standardized AEPD
cells used in the anchor paper and in Section~\ref{sec:montecarlo}: a
Gaussian cell A0, and four asymmetry levels A1--A4 in mirror pairs (L/R),
ranging from pure mass asymmetry with both tail shapes Gaussian (A1) to a
boundary cell A4 with one tail shape $p = 0.8$ and the other $3.0$.

\subsection{The reachability squeeze}
\label{sec:squeeze}

The AEPD location score at a cell with tail shapes $(p_1, p_2)$ consists of
two half-line power columns with exponents $p_1 - 1$ and $p_2 - 1$. The
frozen map's first rung spans $p_2(\alpha) \in [1/2, 2]$ over the regular
domain, so the dictionary can represent the maximum-likelihood score
exactly when the required exponents lie in $[1/2, 2]$, i.e.\ for tail
shapes in $[3/2, 3]$. On the frozen panel this splits cleanly: shapes
$2.0$ and $3.0$ are reachable (the latter exactly at the edge
$\alpha = 1$); shape $1.2$ requires exponent $0.2$, unreachable in the
regular domain at any order $S \le 6$; shape $0.8$ requires exponent
$-0.2$, outside the map entirely. The heavy-tailed half of the panel is
structurally unrepresentable; this is a limit of the parametrization, and
raising the order does not remove it.

Table~\ref{tab:pa1} quantifies the squeeze from above: the Cram\'er--Rao
floor $\gfac_{\CR} = 1/(c_2 I)$ against the best attainable ladder at
$S = 2, 3, 4$ over the control grid, with the dictionary's split point
aligned to the density's mode.

\begin{table}[t]
\centering
\caption{The squeeze at the oracle level: Cram\'er--Rao floor against the
best attainable $\gfac$ at orders $S = 2, 3, 4$, split aligned to the mode
(population quadrature; mirror cells agree by Theorem~\ref{thm:t2} and are
reported once).}
\label{tab:pa1}
\begin{tabular}{lrrrrrr}
\toprule
cell & $g_{\mathrm{CR}}$ & $g(S{=}2)$ & $g(S{=}3)$ & $g(S{=}4)$ & CR gap (\%) & $S{=}3$ over $S{=}2$ (\%) \\
\midrule
A0 & 1.0000 & 1.0000 & 1.0000 & 1.0000 & 0.00 & 0.00 \\
A1 & 0.7832 & 0.7832 & 0.7832 & 0.7832 & 0.00 & 0.00 \\
A2 & 0.6563 & 0.6593 & 0.6565 & 0.6563 & 0.00 & 0.45 \\
A3 & 0.9220 & 0.9306 & 0.9226 & 0.9220 & 0.01 & 0.92 \\
A4 & 0.5887 & 0.6771 & 0.6084 & 0.5981 & 1.59 & 11.67 \\
\bottomrule
\end{tabular}
\end{table}

\emph{On pure mass asymmetry the ladder adds nothing.} At A1 the aligned
$S = 2$ system attains the Cram\'er--Rao floor exactly, and every further
rung adds exactly zero. The required exponent there is $1$, so the optimum
sits at the expectile point $\alpha = 1/2$: on a third of the panel the
optimal HL-PATP \emph{is} expectile regression. At the moderate cells
(A2, A3) the remaining gaps are fractions of a percent.
\emph{The ladder earns where the map cannot reach}: the only serious rung
gain is at the boundary cell A4 ($11.7\%$ from $S = 3$ over $S = 2$),
where the required exponent is outside the map, and even there $1.6\%$ to
the floor remains.

\subsection{Ladder against split point: the oracle ablation}
\label{sec:e4ab}

The natural competitor to a deeper ladder is a free split point. From the
same $S = 2$, $k = 0$ base, one upgrade adds rungs ($S = 3$ or $4$, five
or seven columns, no new control). The other frees $k$ ($S = 2$, three
columns, one new control), which is essentially the structure of the AEPD
maximum-likelihood score, i.e.\ prior art. On the frozen panel the ladder
wins the strong-asymmetry cells (A2: $1.10\%$ against $0.73\%$; A4:
$3.03\%$ against $1.71\%$). The free split wins A1 and A3; at A1 it
attains the floor exactly, while the ladder takes only $69\%$ of that
gain. On A4 the combination is sharply superadditive ($10.8\%$ against
$4.7\%$ for the sum of the parts).

A sweep over a $(p_{\mathrm{left}}, p_{\mathrm{right}})$ plane of tail
shapes shows the structure more clearly. Every decisive ladder win sits
\emph{on the symmetric diagonal}, where Theorem~\ref{thm:t4} makes the
two-sided construction exactly neutral; the credit there belongs to the
one-parameter family of the anchor paper. Off the diagonal no ladder win
exceeds $1\%$, and where the free split wins, it wins large (up to
$16.6\%$). At the oracle level, then, the constructive upgrade would be to
make the split point a third control. The rest of this section prices
that choice.

\subsection{A cheap split point: the median, tested and rejected}
\label{sec:median}

A third control must be selected; a plug-in statistic need not. The
natural candidate is the residual median: $\sqrt{N}$-consistent,
tuning-free, and it divides the sample 50/50, which matters because each
one-sided moment is estimated from its own half-line only. In the AEPD
parametrization the mass left of the mode is an explicit parameter
$\tau$, so at $\tau = 1/2$ the median sits on the mode exactly, and at the
$\tau = 1/2$ cells the median captures $99.4\%$ of the free split's gain.
But at A1 it captures $25.9\%$, at A3 zero, and at A4 it is \emph{worse
than nothing}: the population $\gfac$ rises from $0.6885$ to $0.6957$. At
A4 the classical mean--median--mode ordering fails (the mode sits at mass
fraction $0.700$, the mean at $0.539$, the median at $0.500$), so moving
to the median moves \emph{away} from the mode. The target is the mode, and
a plug-in need not cost a control, but the median is not a consistent mode
proxy.

The test leaves a selection rule for split-point estimators. If the
population minimum of $\gfac(k)$ is interior and quadratic, a split
estimated at rate $n^{-r}$ costs $O(n^{-2r})$ in efficiency, negligible
against the $\sqrt{N}$ noise iff $r > 1/4$: a half-sample mode estimator
($n^{-1/3}$) passes, a kernel mode estimator ($n^{-1/5}$) does not. The
rule, however, presupposes that $\gfac(k)$ \emph{has} a unique interior
minimum. It does not always, and the failure is forced by the reflection
theorem.

\subsection{Non-unimodality at $S=2$, forced by reflection}
\label{sec:unimodality}

\begin{figure}[t]
\centering
\includegraphics[width=\textwidth]{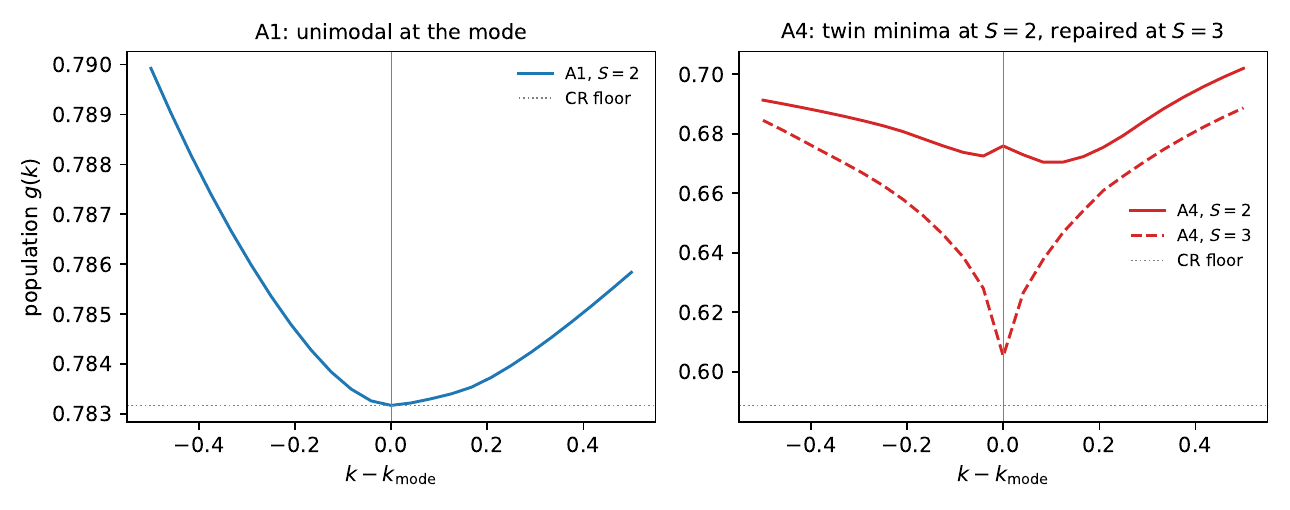}
\caption{Population efficiency $\gfac(k)$ of the $S = 2$ dictionary as a
function of the split point $k$ (offset from the mode), best controls per
$k$ on a fine grid ($\Delta\alpha = 0.02$). Left: at A1 the criterion is
unimodal with its minimum exactly at the mode, on the Cram\'er--Rao floor.
Right: at A4 the $S = 2$ criterion (solid) has \emph{twin interior minima}
with a local maximum at the mode; the $S = 3$ criterion (dashed) restores
a unique interior minimum at the mode and cuts the gap to the floor from
$13.9\%$ to $2.8\%$.}
\label{fig:kink}
\end{figure}

Figure~\ref{fig:kink} shows the population criterion $\gfac(k)$ at the
two extreme panel cells. At A1 it is unimodal with minimum exactly at the
mode. At A4, at $S = 2$, it is \emph{not unimodal}: two interior minima
at offsets $-0.042$ and $+0.083$ ($\gfac = 0.6725$ and $0.6704$) flank a
local maximum at the mode ($\gfac = 0.6759$); a coarse grid and a
five-fold finer one agree quantitatively, so this is not a grid artefact.
The minimizing controls show the mechanism. The left minimum sits at
$(\aP, \aM) = (0.02, 0.42)$ and the right at $(0.64, 0.02)$, mirror images
under the control involution of Theorem~\ref{thm:t2}. The reflection
theorem \emph{forces} this pairing: where the score is representable the
two branches coincide at a symmetric optimum, and where it is not, they
split. Consistently with Section~\ref{sec:squeeze}, at A4 the required
exponent is outside the map, the dictionary cannot represent the score at
the split, and the optimum escapes it in both mirror directions.

At $S = 3$, on the same law and the same fine grid, unimodality is
restored: a unique interior minimum, exactly at the mode, with the gap to
the floor cut from $13.9\%$ to $2.8\%$.

\subsection{The boundary of the pathology and its repair}
\label{sec:e5c}

\begin{table}[t]
\centering
\caption{Unimodality of the population criterion $\gfac(k)$ across the
frozen panel: number of interior local minima, shape verdict, and gap to
the Cram\'er--Rao floor, at $S = 2$ and $S = 3$ (population quadrature;
mirror cells agree by Theorem~\ref{thm:t2} and are reported once; the
Gaussian cell is flat at $\gfac \equiv 1$ by Theorem~\ref{thm:t7}, so its
minima counter reads numerical noise). The panel scan uses a coarser
control grid than Figure~\ref{fig:kink}; on the fine grid the A4 gaps
are $13.9\%$ and $2.8\%$, as quoted in the text.}
\label{tab:e5c}
\begin{tabular}{lcllcll}
\toprule
& \multicolumn{3}{c}{$S=2$} & \multicolumn{3}{c}{$S=3$} \\
\cmidrule(lr){2-4}\cmidrule(lr){5-7}
cell & \#min & shape & CR gap (\%) & \#min & shape & CR gap (\%) \\
\midrule
A0 & 0 & flat (neutral) & 0.00 & 2 & twin minima & 0.00 \\
A1 & 1 & unimodal at mode & 0.00 & 1 & unimodal at mode & 0.00 \\
A2 & 1 & unimodal, off mode & 0.35 & 1 & unimodal at mode & 0.04 \\
A3 & 1 & unimodal, off mode & 0.64 & 1 & unimodal at mode & 0.07 \\
A4 & 2 & twin minima & 14.07 & 1 & unimodal at mode & 3.34 \\
\bottomrule
\end{tabular}
\end{table}

Table~\ref{tab:e5c} runs the same diagnosis across the panel, and a
$(p_{\mathrm{left}}, p_{\mathrm{right}})$ plane slice sharpens it into a
rule. The cause is \emph{not} heavy tails: cells with a far-out-of-map
left tail ($0.7$--$0.9$) but a mild right tail ($1.6$) are cleanly
unimodal at the mode at $S = 2$. What breaks $S = 2$ is a tail of shape
$3.0$, whose required exponent $2.0$ is the exact \emph{maximum} of the
first rung's range, attained only at the edge $\alpha = 1$:
\begin{quote}
$S = 2$ loses unimodality exactly when one semi-axis pins its control to
the edge of the map. How far the \emph{other} semi-axis is out of reach
is irrelevant.
\end{quote}
In every one of the fifteen cells examined, $S = 3$ restores a unique
interior minimum at the mode and cuts the floor gap, sometimes tenfold. No
counterexample to the repair is known.

This reframes a defect recorded against the adaptive selector, the
observed symptom ``the selector drifts to its boundary''. On the laws just
characterized the population optimum \emph{is} at the boundary, because
the map runs out at $\alpha = 1$ before the optimum is reached. The drift
follows from the exhaustion of the map, and that is what needs
stabilizing.

\subsection{The cost of the repair and the hold on adaptive selection}
\label{sec:wall}

The restored minimum is sharp: at A4, the curvature of $\gfac(k)$ at the
mode is ${\approx}\,25.5$ at $S = 3$ against ${\approx}\,0.08$ at A1. The
local loss is ${\approx}\,12.7\,\delta^2$ for a split error $\delta$, so
staying within $0.17\%$ of the optimum requires localizing the mode to
$\delta < 0.009$ standardized units. At the $n^{-1/3}$ rate of a
half-sample mode estimator, that takes a sample of order $10^{6}$. The two
orders sit on opposite sides of a trade. $S = 2$ offers a flat, bimodal
criterion: easy to be near-optimal, impossible to identify. $S = 3$ offers
a unique sharp optimum: identifiable in principle, expensive to localize.
Any adaptive-controls program for this dictionary has to resolve this
trade.

A second, independent reason keeps the adaptive level on hold. If the
population optimum of the controls is \emph{interior}, stationarity makes
the efficiency cost of selection second-order, by the same Cauchy--Schwarz
argument that renders the weights Neyman-orthogonal in
Corollary~\ref{thm:t11}, transported to the controls. We verify the
quadratic signature numerically on an interior case.
\vtag{S1a} But on the frozen panel the optimum is \emph{not} interior:
at A4 the two-sided $\kap$ is maximized at the corner of the admissible
box, $(\aP, \aM) = (0.98, 0.02)$, with $\kap$ strictly decreasing
inward. \vtag{S1b} At a corner the gradient does not vanish, the
second-order shelter does not apply, and selection error enters the
efficiency at \emph{first} order. The hold on adaptive selection and
post-selection inference is therefore a boundary phenomenon. There are two
exits: a first-order expansion for a constrained optimum with an active
bound, or an admissible set whose optimum is interior. By
Theorem~\ref{thm:t5} and the conditioning ceiling of
Section~\ref{sec:ceiling}, the second cannot be obtained by widening the
grid toward $1/2$.
\section{Monte Carlo at declared levels}
\label{sec:montecarlo}

\subsection{Protocol}
\label{sec:protocol}

All experiments run on the primary linear harness of
Section~\ref{sec:asymptotics}: $y_t = 1 + x_t + \xi_t$ on a deterministic
equispaced design with $N^{-1}\sum x_t = 0$, $N^{-1}\sum x_t^2 = 1$, so the
slope-variance ratio against OLS estimates $\gfac$ directly. The noise
panel is frozen: nine standardized AEPD cells, a Gaussian cell A0 and
four asymmetry levels in mirror pairs, from pure mass asymmetry with
Gaussian tail shapes (A1: $\tau = 0.3/0.7$, $p = 2/2$) through mixed
shape asymmetry (A2: $\tau = 0.5$, $p = 1.2/3.0$; A3: $\tau = 0.3/0.7$,
$p = 1.2/3.0$) to the boundary pair (A4: $\tau = 0.3/0.7$, $p = 0.8/3.0$),
where one tail shape sits below the AEPD maximum-likelihood regularity
threshold $p = 1$ and outside the reach of the frozen map
(Section~\ref{sec:squeeze}). All methods within a replication share the
same draws (common random numbers); confidence intervals for ratios are
paired bootstrap percentile intervals over replications; ``confirmed''
below always means the paired interval excludes one. Systems whose scaled
Gram matrix has condition number above $10^{8}$ ($10^{6}$ in the $S = 3$
study) fall back to the anchor-only score, and the fallback is counted, not
hidden; in the coverage study no replication failed the gate. Sample sizes are $N \in \{200, 1000, 4000\}$ with
$1000$ replications per cell (coverage study: $2000$; the E1 pilot and the
$S = 3$ study state their own sizes). Every number in
this section is generated from archived result files by a single script,
and each table names its source artifact in the code supplement
(Appendix~\ref{app:repro}).

Levels are declared per experiment: E1--E2 test the \emph{feasible-fixed}
theory of Section~\ref{sec:asymptotics} against its oracle targets;
E4c--E4d are the \emph{equal-budget feasible} program, and the $S = 3$
study of Section~\ref{sec:s3feasible} extends it, with its own sample
sizes, to data-chosen controls; the closing panel
is a negative stress test outside the theory's assumptions.

\subsection{E1: the feasible slope tracks the oracle factor}

Table~\ref{tab:e1} compares the feasible fixed-control HL-PATP one-step
against the population $\gfac$ at $N = 1000$. The controls are one pair,
$(\aP, \aM) = (0.45, 0.75)$, fixed before the run and shared by every
cell; it is not the population-optimal pair, and the oracle column is the
population $\gfac$ at that pair. This is a pilot of $100$ replications
per cell with $200$ bootstrap resamples, so its intervals are wide. The
bootstrap interval covers the oracle factor in every panel cell,
consistent with Corollary~\ref{cor:t11prime}: at this precision the
plug-in layer leaves no visible first-order trace on the slope.

\begin{table}[t]
\centering
\caption{E1: slope-variance ratio of the feasible HL-PATP one-step against
OLS at $N = 1000$ (fixed controls $(0.45, 0.75)$ in every cell, $100$
replications), with the population factor $\gfac$ at those controls and
bootstrap 95\% intervals ($200$ resamples). Source: archived study
\texttt{linear\_regression\_pilot}.}
\label{tab:e1}
\begin{tabular}{lrrcc}
\toprule
cell & $g$ (oracle) & $\widehat{\mathrm{Var}}$-ratio & 95\% CI & covers $g$ \\
\midrule
A0 & 1.0000 & 1.014 & [0.977, 1.056] & \checkmark \\
A1L & 0.7880 & 0.790 & [0.694, 0.924] & \checkmark \\
A1R & 0.8386 & 0.872 & [0.736, 1.025] & \checkmark \\
A2L & 0.6920 & 0.739 & [0.604, 0.906] & \checkmark \\
A2R & 0.6711 & 0.704 & [0.561, 0.854] & \checkmark \\
A3L & 0.9714 & 0.984 & [0.927, 1.062] & \checkmark \\
A3R & 0.9756 & 0.987 & [0.925, 1.051] & \checkmark \\
A4L & 0.7250 & 0.759 & [0.641, 0.921] & \checkmark \\
A4R & 0.7945 & 0.799 & [0.667, 0.950] & \checkmark \\
\bottomrule
\end{tabular}
\end{table}

\subsection{E2: the predicted intercept under-coverage}

Table~\ref{tab:e2} reports the coverage study on three representative
cells in the same-sample regime. The slope's sandwich intervals are
nominal for $N \ge 1000$, confirming Proposition~\ref{prop:t12}. The
intercept's collapse to $2\Phi(z\sqrt{\gfac}) - 1$ matches
Proposition~\ref{prop:pcov} cell by cell. In the sharpest case,
$\gfac = 0.664$ predicts $0.820$ at $90\%$ nominal and delivers
$0.827/0.816$ at $N = 1000/4000$; at $95\%$ it predicts $0.890$ and
delivers $0.890/0.889$. The cross-fitted regime is indistinguishable
from same-sample to Monte Carlo accuracy: intercept coverage at $95\%$
differs by at most $0.010$ against interval widths of $0.023$. The
external pilot ($\rho = 1$) differs by at most $0.013$ at $N \ge 1000$
and $0.029$ at $N = 200$. This is what Remark~\ref{rem:crossfit} and
Theorem~\ref{thm:t13} require, since all three schemes are the
$\rho = 1$ case.

\begin{table}[t]
\centering
\caption{E2: empirical 90\% coverage in the same-sample regime, against
the P-COV prediction \eqref{eq:pcov} for the intercept. Slope coverage is
nominal at $N \ge 1000$; intercept coverage collapses to the predicted
level, not below it. Source: archived study
\texttt{linear\_regression\_e2}.}
\label{tab:e2}
\begin{tabular}{lrrrr}
\toprule
cell / $N$ & $g$ & $\beta_0$ cov.\ (90\%) & predicted & $\beta_1$ cov.\ (90\%) \\
\midrule
A0 / 200 & 1.000 & 0.886 & 0.900 & 0.864 \\
A0 / 1000 & 1.000 & 0.900 & 0.900 & 0.889 \\
A0 / 4000 & 1.000 & 0.900 & 0.900 & 0.897 \\
A2L / 200 & 0.664 & 0.819 & 0.820 & 0.876 \\
A2L / 1000 & 0.664 & 0.827 & 0.820 & 0.901 \\
A2L / 4000 & 0.664 & 0.816 & 0.820 & 0.899 \\
A3L / 200 & 0.949 & 0.875 & 0.891 & 0.845 \\
A3L / 1000 & 0.949 & 0.875 & 0.891 & 0.884 \\
A3L / 4000 & 0.949 & 0.898 & 0.891 & 0.905 \\
\bottomrule
\end{tabular}
\end{table}

\subsection{E4c: the equal-budget ablation}
\label{sec:e4c}

Section~\ref{sec:e4ab} ended with an oracle-level endorsement of the free
split point. The feasible study prices it. The methods start from one
shared OLS fit and follow one budget discipline: every method estimates
all of its own nuisance quantities from the same draws. We compare the
fixed feasible $S = 2$
base ($k = 0$, controls frozen at the population argmin, a feasible-fixed
level choice) against its three upgrades: the ladder ($S = 3$, $k = 0$),
the estimated split (half-sample mode estimator, the $n^{-1/3}$ rate that
passes the $r > 1/4$ rule of Section~\ref{sec:median}), and both. As
prior-art competitors we run PMM2 and PMM3 (integer-moment polynomial
maximization) and the feasible AEPD maximum-likelihood score with all
five density parameters refit per replication.

\begin{table}[t]
\centering
\caption{E4c: paired MSE ratios of each HL upgrade against the fixed
feasible $S=2$ base at $N = 4000$ (ratio $>1$: upgrade worse;
$\downarrow$/$\uparrow$ mark paired-bootstrap-confirmed worse/better).
The oracle split (\emph{shift, oracle $k$}) is a diagnostic arm, not a
feasible method. Source: archived study \texttt{e4c\_feasible\_ablation}.}
\label{tab:e4c}
\begin{tabular}{lrrrr}
\toprule
cell & ladder $S{=}3$ & shift (oracle $k$) & shift ($\hat k$) & both ($\hat k$) \\
\midrule
A0 & 1.066$^{\downarrow}$ & 0.992 & 1.060$^{\downarrow}$ & 1.159$^{\downarrow}$ \\
A1L & 1.012 & 1.003 & 0.998 & 1.125$^{\downarrow}$ \\
A1R & 1.001 & 1.008 & 1.078$^{\downarrow}$ & 1.116$^{\downarrow}$ \\
A2L & 1.007 & 1.001 & 1.040$^{\downarrow}$ & 1.280$^{\downarrow}$ \\
A2R & 1.011 & 1.005 & 1.040$^{\downarrow}$ & 1.244$^{\downarrow}$ \\
A3L & 1.062$^{\downarrow}$ & 0.988 & 1.069$^{\downarrow}$ & 1.233$^{\downarrow}$ \\
A3R & 1.028$^{\downarrow}$ & 0.994 & 1.035$^{\downarrow}$ & 1.209$^{\downarrow}$ \\
A4L & 0.994 & 0.986 & 1.123$^{\downarrow}$ & 1.293$^{\downarrow}$ \\
A4R & 0.993 & 0.985 & 1.135$^{\downarrow}$ & 1.262$^{\downarrow}$ \\
\bottomrule
\end{tabular}
\end{table}

Table~\ref{tab:e4c} is negative for every upgrade. At $N = 4000$
\emph{no} upgrade is confirmed better than the base in any cell. The
estimated split is confirmed \emph{worse} in eight cells of nine.
Estimating both is confirmed worse in all nine, by $26$--$29\%$ on the A4
pair. Section~\ref{sec:wall} predicts this: the repaired optimum demands
split accuracy $\delta < 0.009$, while the half-sample mode delivers a
standard deviation near $0.2$ at these sizes. Even the diagnostic
\emph{oracle} split only ties the base everywhere, although it is handed
the population-optimal $k$ for free (the best of nine split points within
$\pm 0.8$ of the mode, plus $0$ and the mode, with controls on a $0.05$
grid). The oracle ranking of Section~\ref{sec:e4ab} thus inverts at the
feasible level. Added dictionary dimension is cheap: the ladder arm ties
or loses fractions of a percent, except where its conditioning bites. An
estimated control is expensive. The upgrade endorsed at the oracle level
does not survive its own estimation cost at these sample sizes.

\begin{table}[t]
\centering
\caption{E4c: the fixed feasible $S=2$ base against its prior-art
competitors, paired MSE ratios (ratio $<1$: base better;
$\uparrow$/$\downarrow$ mark confirmed better/worse). Source: archived
study \texttt{e4c\_feasible\_ablation}.}
\label{tab:e4ccomp}
\begin{tabular}{lrrrr}
\toprule
& \multicolumn{2}{c}{vs PMM3} & \multicolumn{2}{c}{vs AEPD MLE} \\
\cmidrule(lr){2-3}\cmidrule(lr){4-5}
cell & $N{=}200$ & $N{=}4000$ & $N{=}200$ & $N{=}4000$ \\
\midrule
A0 & 1.066$^{\downarrow}$ & 1.013$^{\downarrow}$ & 1.041 & 1.006 \\
A1L & 0.999 & 0.973$^{\uparrow}$ & 0.976 & 1.001 \\
A1R & 1.033$^{\downarrow}$ & 0.974$^{\uparrow}$ & 0.978 & 1.009 \\
A2L & 1.018 & 0.988 & 0.943$^{\uparrow}$ & 1.009 \\
A2R & 1.000 & 0.983$^{\uparrow}$ & 0.951$^{\uparrow}$ & 0.998 \\
A3L & 1.023 & 0.973$^{\uparrow}$ & 0.991 & 1.023 \\
A3R & 1.001 & 0.979 & 1.020 & 1.031$^{\downarrow}$ \\
A4L & 1.007 & 0.969$^{\uparrow}$ & 0.970 & 1.069$^{\downarrow}$ \\
A4R & 1.009 & 0.965$^{\uparrow}$ & 0.918$^{\uparrow}$ & 0.893$^{\uparrow}$ \\
\bottomrule
\end{tabular}
\end{table}

Against the competitors (Table~\ref{tab:e4ccomp}) the results are mixed.
Versus PMM3, the base is confirmed better in six of nine cells at
$N = 4000$ (by $1.7$--$3.5\%$) and in none at $N \le 1000$: the half-line
dictionary's larger nuisance layer must burn off before its asymptotic
edge shows. Versus the feasible AEPD MLE at $N = 4000$ the base is
confirmed better once (A4R), worse twice, and statistically tied six
times; at $N = 200$ the moment methods win the strong-asymmetry cells
outright. Each of these single-$N$ verdicts mixes score efficiency with
nuisance-estimation cost, which is the confusion the comparison
philosophy of the Introduction warns against. The next experiment
separates the two.

\subsection{E4d: the nuisance premium, measured and decomposed}
\label{sec:e4d}

Every method in E4c is run twice on identical draws: once feasible, and
once with its non-informative layer, and nothing else, replaced by
population values (moments and weights for the moment methods; the true
standardized density parameters and population Fisher information for the
MLE). The paired ratio $\mathrm{MSE}(\text{feasible}) /
\mathrm{MSE}(\text{oracle-nuisance})$ is then the pure price of the
nuisance layer, cell by cell and size by size; the feasible arms
reproduce E4c bit for bit, and the population floors validate against the
quadrature of Table~\ref{tab:pa1} to $10^{-6}$.

\begin{table}[t]
\centering
\caption{E4d: the price of the non-informative layer, as the paired ratio
MSE(feasible)/MSE(oracle-nuisance), panel mean over the eight asymmetric
cells, and the boundary cell A4 separately for the MLE. Source: archived
study \texttt{e4d\_nuisance\_premium}.}
\label{tab:e4d}
\begin{tabular}{lrrr}
\toprule
method (nuisance layer) & $N{=}200$ & $N{=}1000$ & $N{=}4000$ \\
\midrule
PMM2 (2 moments) & 0.999 & 0.995 & 0.999 \\
PMM3 (4 moments) & 1.029 & 0.998 & 0.998 \\
HL-PATP $S{=}2$ (4 one-sided moments per semi-axis) & 1.066 & 1.015 & 1.002 \\
AEPD MLE (5 density parameters) & 1.101 & 1.039 & 1.028 \\
\midrule
AEPD MLE on the boundary cell A4 & 1.145 & 1.149 & 1.163 \\
\bottomrule
\end{tabular}
\end{table}

\begin{figure}[t]
\centering
\includegraphics[width=0.72\textwidth]{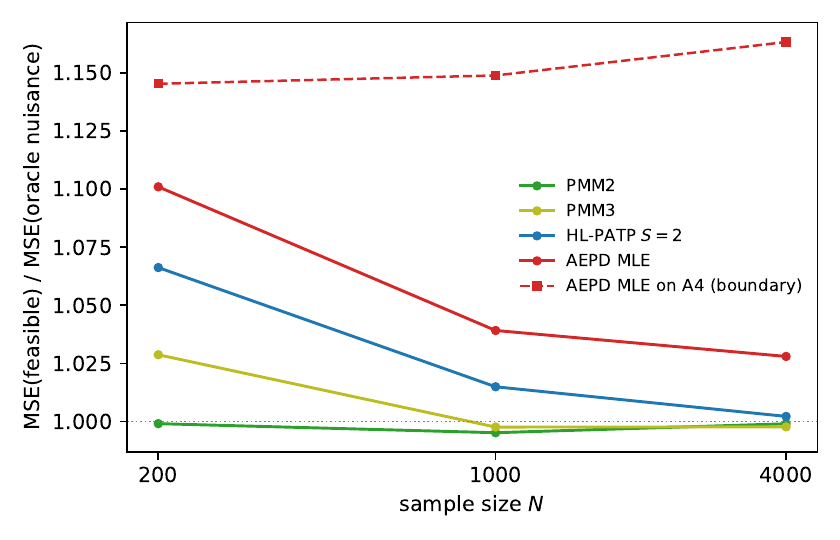}
\caption{E4d: nuisance-layer price by sample size. Solid lines: panel
mean over the eight asymmetric cells. Dashed: the AEPD MLE on the
boundary cell A4, where its own regularity fails ($p = 0.8$) and the
layer price never decays. Source: archived study
\texttt{e4d\_nuisance\_premium}.}
\label{fig:e4d}
\end{figure}

Table~\ref{tab:e4d} and Figure~\ref{fig:e4d} show the following.

At $N = 200$ the price ranks by the complexity of the layer: two integer
moments (PMM2, ${\approx}0\%$), four integer
moments (PMM3, ${\approx}3\%$), four one-sided fractional moments on each
semi-axis plus weights (HL-PATP, ${\approx}7\%$), five density parameters (AEPD MLE,
${\approx}10\%$). For the moment methods the price burns out by
$N \approx 10^{3}$, the empirical face of the $O(1/N)$ orthogonality of
Corollary~\ref{thm:t11}.

The MLE's layer price on the boundary pair never decays:
$1.145/1.149/1.163$ at $N = 200/1000/4000$ on A4R, where the shape
parameter presses against its own regularity boundary. This
\emph{reclassifies} the E4c verdicts on A4. The base's confirmed win over
the MLE on A4R measures the competitor's nuisance pathology, not a virtue
of the half-line score, and the mirror split of the A4 verdicts has the
same origin. A win on an opponent's nonregular cell is quoted here only
together with the opponent's own premium.

Quasi-efficiency under a priori uncertainty, the Kunchenko school's stated
rationale (Section~\ref{sec:intro}), becomes a measured quantity. At
$N = 200$ the moment methods are confirmed better than the feasible MLE on
the strong-asymmetry cells (paired ratios down to $0.90$) \emph{despite
strictly worse asymptotes}, because the difference of nuisance premia
exceeds the asymptotic gap. As $N$ grows the premia vanish and the verdict
reverses.

\subsection{\texorpdfstring{$S = 3$}{S = 3} with data-chosen controls}
\label{sec:s3feasible}

The ablation above runs at $S = 2$. Because the ladder's second rung is
what restores identifiability in Section~\ref{sec:kink}, we also ran the
feasible study at $S = 3$ on the primary harness: $600$ replications,
$N \in \{500, 2000, 8000\}$, two asymmetric cells (A2L, A4L) and one
symmetric heavy-tailed cell (S100, the Laplace law: AEPD with
$\tau = 0.5$, $p = 1/1$). The comparator is the classical integer-power
stochastic polynomial of the same dimension, five columns (PMM5). Ratios
below are paired slope-variance ratios with paired-bootstrap intervals.

With the controls frozen at their population optimum (the feasible-fixed
level), the half-line margin over PMM5 is what the population values
predict. On A2L it is a tie at every $N$ ($0.979$, $1.001$, $1.009$), as
expected from a population margin of about half a percent. On A4L it is a
tie at $N = 500$ and a confirmed $0.954$ $[0.914, 0.997]$ and $0.959$
$[0.923, 0.995]$ at $N = 2000$ and $8000$. On S100 it is a tie at
$N = 500$ and a confirmed $0.793$ and $0.761$ at the larger sizes.

Choosing the pair $(\aP, \aM)$ per replication, by minimizing the
feasible $\gfac$ on a grid of step $0.1$ that excludes controls within
$0.02$ of the midpoint, costs more than that margin on
the asymmetric cells. Against the frozen controls the selected arm has
variance ratios $1.334$, $1.201$, $1.058$ on A2L and $1.138$, $1.147$,
$1.070$ on A4L, all confirmed worse. On A4L this is one and a half to
three times the confirmed $4$--$5\%$ margin over PMM5. On the symmetric cell the
selector costs nothing ($0.980$, $0.974$, $1.009$, all ties), because T4
makes the criterion flat along the diagonal. There, however, the gain
over PMM5 comes from the fractional exponents and not from the half-line
split: against the one-parameter PATP of the same order the half-line
dictionary is confirmed worse on S100 ($1.057$, $1.069$, $1.025$), while
on the asymmetric cells it is confirmed better ($0.72$--$0.93$).

So the regime the construction was built for, an asymmetric law with
controls chosen from the data, does not beat classical PMM5 at $S = 3$
for $N \le 8000$. The selector cost decays ($1.33 \to 1.20 \to 1.06$ on
A2L), so whether it vanishes before the margin does at larger $N$ is
open; a finer grid would lower it, but not to zero. Source: archived
study \texttt{hl\_patp\_s3\_mc} (\texttt{hl\_patp\_s3\_mc.py --reps 600};
paired ratios and bootstrap intervals by \texttt{analyse\_hl\_patp\_s3\_mc.py}).

\subsection{The infinite-variance panel: a negative result}
\label{sec:cauchy}

Under Cauchy-type noise $c_2$ does not exist, so $\gfac$, OLS-relative
ratios, RMSE efficiencies, and every regular coverage statement are
undefined. The anchor paper already names infinite variance as the
family's boundary, and the two-sided extension does not move it.
Table~\ref{tab:cauchy} reports the inherited infinite-variance panel
(nonlinear harmonic harness) in the only admissible currency, medians and
catastrophic rates. No HL-PATP variant is usable there, and several are
strictly worse than the robust baselines. We retain the panel as a stress
test so that the positive tables above are not over-read.

\begin{table}[t]
\centering
\caption{Negative stress test on the inherited infinite-variance panel
(harmonic harness, $N = 200$): median trace of squared parameter error
and catastrophic-failure rate. Median metrics only; no variance-based
efficiency is defined on this panel. Source: archived study
\texttt{mirror\_eatp\_cauchy}.}
\label{tab:cauchy}
\begin{tabular}{llrrrrr}
\toprule
cell & metric & NLS & PMM2 & PMM3 & PATP & HL-PATP (grid) \\
\midrule
C-asym-2 & median trace & 16.62 & 8.80 & 6.42 & 4.41 & 4.72 \\
 & catastrophic rate & 0.98 & 0.95 & 0.91 & 0.89 & 0.89 \\
C-asym-4 & median trace & 17.69 & 17.22 & 17.00 & 16.83 & 16.71 \\
 & catastrophic rate & 1.00 & 1.00 & 0.99 & 0.98 & 0.98 \\
C-mirror-2 & median trace & 16.65 & 13.60 & 8.69 & 6.64 & 7.17 \\
 & catastrophic rate & 0.98 & 0.96 & 0.91 & 0.90 & 0.90 \\
C-narrow & median trace & 16.39 & 5.84 & 4.56 & 3.60 & 3.70 \\
 & catastrophic rate & 0.96 & 0.90 & 0.89 & 0.85 & 0.85 \\
C-sym-1 & median trace & 13.80 & 5.14 & 3.80 & 3.13 & 3.33 \\
 & catastrophic rate & 0.88 & 0.82 & 0.77 & 0.75 & 0.76 \\
\bottomrule
\end{tabular}
\end{table}
\section{Discussion}
\label{sec:discussion}

This project pre-registered, in its research contract, a falsification
criterion for the practical estimator claim: the claim ends if a fair
equal-budget control removes the HL-PATP advantage.
Section~\ref{sec:e4c} triggered that criterion. The paper is positioned
accordingly, as the exact structure theory of the two-sided PATP space
together with a negative feasible study, and has not been repositioned
around a softer benchmark after the fact. We close by separating what
survives, what is open, and what is rejected.

\paragraph{What survives.}
The structure program stands on proof. It comprises exact nesting,
reflection equivariance, the Schur form of the gain with its equality
characterization, symmetric and Gaussian neutrality, the corrected
rank-two midpoint collapse onto expectile directions, the closed form for
the minimal system with its four reductions, and the exact regular domain.
Specializing the rank-one plug-in theorem of
\citet{kunch_rankone_zabolotnii_2026}, it also gives the exact price of
the plug-in for the intercept, with its confirmed coverage prediction and
pilot-ratio law. Independently, the identifiability result of
Section~\ref{sec:kink} is a positive finding that the efficiency tables
could not have delivered. The ladder's second rung converts the
split-point criterion from a provably bimodal objective, whose twin optima
are forced by the reflection theorem, into one with a unique interior
minimum at the mode, in every cell examined. The nuisance-premium
decomposition of Section~\ref{sec:e4d} turns the school's quasi-efficiency
rationale into a measured, reusable protocol. A comparison of moment
methods with maximum likelihood that reports a single sample size without
both premia may be confounded, as it is on the panel studied here.

\paragraph{What is open.}
Adaptive selection of the controls, and all post-selection inference, stay
on hold for the boundary reason of Section~\ref{sec:wall}. Lifting the
hold requires either a constrained-optimum expansion or an admissible set
with an interior optimum, and the second route is blocked toward the
midpoint by degeneracy and conditioning at once. It is open whether the
cost of choosing the controls at $S = 3$ vanishes before the half-line
margin does, at sample sizes beyond $8000$
(Section~\ref{sec:s3feasible}). It is open whether the diagonal is
globally optimal for symmetric laws. Transport of the feasible theory to
nonlinear regression functions is deliberately unclaimed. The inherited
harmonic harness was retained only as a transport test of the nonlinear
one-step machinery; its identification argument does not carry over
(Theorem~\ref{thm:t9prime} covers fixed designs with $\theta$-free
gradients), and no feasible covariance or coverage number is published
from it. External validity on real data has not been attempted here.

\paragraph{What is rejected, by this paper's own results.}
That HL-PATP is a generally better estimator. Under equal budgets its
estimated refinements lose to its own fixed base, and the base's edge over
PMM3 appears only at $N = 4000$ and only by $1.7$--$3.5\%$. At $S = 3$,
with controls chosen from the data, it does not beat PMM5 on asymmetric
laws up to $N = 8000$. That asymmetry of the law implies a strict
two-sided gain: the correct criterion is the Schur residual, and it
vanishes under symmetries regardless of asymmetry elsewhere. That the
family is robust to infinite-variance noise: the Cauchy panel is and
remains a negative result. And that the ladder order can be scaled at
will: the conditioning ceiling caps usable orders at $S \le 6$ in double
precision, comfortably $S \le 4$.

\paragraph{Outlook.}
The results point to two directions. The identifiability mechanism, in
which representability of the score inside a frozen map governs
unimodality of a selection criterion, is stated here for one family.
Nothing in the argument of Section~\ref{sec:e5c} is specific to the AEPD
panel, and a general statement connecting map exhaustion at the control
boundary to multimodality of $\gfac(k)$ would promote an empirical rule to
a theorem. The pilot-ratio law \eqref{eq:pilot} makes the intercept's
price contractible by design. A deployment that already possesses a large
residual archive ($\rho \gg 1$) recovers most of $c_2(1-\gfac)$ for free;
this is a testable design recommendation, and it makes no new estimator
claim.

\bibliographystyle{plainnat}
\bibliography{refs}

\appendix
\section{Proofs}
\label{app:proofs}

This appendix proves the statements whose argument is not given where they
are stated. Throughout, $\Fmat \succ 0$ wherever $h$, $\kap$ or $\gfac$
appear (the convention after Definition~\ref{def:dictionary}),
$\E\xi = 0$, and $c_2 = \E\xi^2$.

\subsection{Exact structure}

\begin{proof}[Proof of Corollary~\ref{cor:t3prime}]
For an invertible $A$ and $z' = Az$ one has $\Fmat' = A\Fmat A^{\top}$ and
$\bvec' = A\bvec$, so
$\kap' = \bvec^{\top}A^{\top}(A\Fmat A^{\top})^{-1}A\bvec = \kap$: the
information is invariant under invertible changes of dictionary. The
matrix $T$ is invertible, since its lower-right block
$\bigl[\begin{smallmatrix} I & I\\ I & -I\end{smallmatrix}\bigr]$ squares
to $2I$. By \eqref{eq:nesting}, the first $S$ entries of $Tz$ are the
centred Form-B PATP dictionary, and the last $S-1$ are the differences
$d_i$. Theorem~\ref{thm:t3} applied to $Tz$ with $z_1 = z^{\mathrm{PATP}}$
and $z_2 = d$, whose hypothesis $T\Fmat T^{\top} \succ 0$ follows from
$\Fmat \succ 0$, gives the displayed identity with
$\Sigma_d = \Fmat_{dd} - \Fmat_{ds}\Fmat_{ss}^{-1}\Fmat_{sd}$ and
$\tilde\bvec_d = \bvec_d - \Fmat_{ds}\Fmat_{ss}^{-1}\bvec_s$, and the
strictness criterion is \eqref{eq:strict}.
\end{proof}

\begin{proof}[Proof of Theorem~\ref{thm:t6}]
By Proposition~\ref{prop:anchors}(1), $p_i(1/2) = 1$ for every $i$, so all
$S-1$ right rungs equal $\varphi^{+} = \xi^{+} - \nup{1}$. The left
exponents $q_i = p_i(\aM)$ are pairwise distinct by
Proposition~\ref{prop:anchors}(3) and differ from $1$ by
Proposition~\ref{prop:anchors}(2), because $\aM \ne 1/2$. Since $\Fmat$ is
the Gram matrix of centred columns in $L^2$, its rank is the dimension of
their span, which is spanned by the $S+1$ functions
$\xi, \varphi^{+}, \varphi_2^{-}, \dots, \varphi_S^{-}$; hence
$\rank\Fmat \le S+1$. Suppose that
$c\,\xi + a\,\varphi^{+} + \sum_i b_i\varphi_i^{-} = 0$ a.s. and that
$\xi$ has a density. On $\{\xi < 0\}$, where $\varphi^{+}$ is constant,
this reads $-c|\xi| - \sum_i b_i|\xi|^{q_i} + \mathrm{const} = 0$ on a set
of positive Lebesgue measure. A nontrivial combination of the distinct
powers $1, q_2, \dots, q_S$ (all positive) and a constant is a nonzero
real-analytic function on $(0,\infty)$ and therefore has only countably
many zeros, so $c = b_i = 0$.
On $\{\xi > 0\}$ what remains is $a(\xi - \nup{1}) = 0$, so $a = 0$. The
$S+1$ functions are thus linearly independent and $\rank\Fmat = S+1$
for every law with a density. A law with finitely many support points on a
half-line can lower the rank, which is why the statement speaks of the
generic rank.
\end{proof}

\begin{proof}[Proof of Theorem~\ref{thm:cf1}]
\emph{The system.} Since $\E\xi = 0$,
$\E[\xi\varphi^{+}] = \E[\xi(\xi^{+})^{p_+}] = \nup{1+p_+} = u$; on
$\{\xi < 0\}$, $\xi = -\xi^{-}$, so
$\E[\xi\varphi^{-}] = \E[(\xi^{-})^{1+p_-}] = \num{1+p_-} = w$. The
diagonal entries are $c_2$ and the variances $V_{\pm}$. The cross entry
is $m_{+}m_{-}$ by Proposition~\ref{prop:crossblock}. The derivatives
$\varphi^{+\prime} = p_{+}(\xi^{+})^{p_+ - 1}\mathbf{1}\{\xi > 0\}$ and
$\varphi^{-\prime} = p_{-}(\xi^{-})^{p_- - 1}\mathbf{1}\{\xi < 0\}$ have
means $\beta_{\pm}$, and the anchor has $\bvec_1 = 1$.

\emph{The closed form.} Take $z_1 = \xi$ in Theorem~\ref{thm:t3}. Then
$\Fmat_{11} = c_2$, $\bvec_1 = 1$, $\kap_1 = 1/c_2$, and the Schur
complement and residual sensitivity are exactly
$\Sigma = \bigl[\begin{smallmatrix} s_{11} & s_{12}\\ s_{12} & s_{22}
\end{smallmatrix}\bigr]$ and $\tilde b = (\tilde b_{+}, \tilde b_{-})$.
With $\Sigma^{-1} = D^{-1}\bigl[\begin{smallmatrix} s_{22} & -s_{12}\\
-s_{12} & s_{11}\end{smallmatrix}\bigr]$, \eqref{eq:schur} gives the
formula for $\kap_2$, and $\gfac = 1/(c_2\kap_2)$ gives the formula for
$\gfac_{\mathrm{HL},2}$. The hypotheses $s_{11} > 0$, $D > 0$ make
$\Sigma \succ 0$, so the quadratic form is nonnegative and vanishes only
at $\tilde b = 0$. Hence $0 < \gfac \le 1$, with equality iff
$\tilde b = 0$.

\emph{Reduction (1).} If $p_{+} = p_{-} = p$ and $\nup{q} = \num{q}$ for
every $q$, then $u = w$, $m_{+} = m_{-}$, $V_{+} = V_{-}$ and
$\beta_{+} = \beta_{-}$, so $s_{11} = s_{22} =: s$ and
$\tilde b_{+} = \tilde b_{-} =: \tilde b$. The quadratic form becomes
$2\tilde b^2/(s + s_{12})$, with
$s + s_{12} = \nup{2p} - 2u^2/c_2$. Since $\nu_q = 2\nup{q}$, this equals
$(p\nu_{p-1} - \nu_{1+p}/c_2)^2/(\nu_{2p} - \nu_{1+p}^2/c_2)$. That is
Theorem~\ref{thm:t3} applied to the PATP pair $(\xi, \sgn(\xi)|\xi|^p)$,
whose covariance with $\xi$ is $\nu_{1+p}$, whose variance is $\nu_{2p}$
(here $\sigma_p = 0$) and whose sensitivity is $p\nu_{p-1}$.

\emph{Reduction (2).} For $\xi \sim N(0, c_2)$, Stein's identity applied to
$(\xi^{+})^{p_+}$ and to $-(\xi^{-})^{p_-}$, both absolutely continuous
because $p_{\pm} > 0$, gives $u = c_2\beta_{+}$ and $w = c_2\beta_{-}$, so
$\tilde b = 0$ and $\gfac = 1$.

\emph{Reduction (4).} For $z = (\xi, \xi^2 - c_2)$ in standardized units
($c_2 = 1$, third and fourth cumulants $c_3$ and $c_4$): $\bvec_2 = \E[2\xi] = 0$,
$\Fmat_{12} = c_3$ and $\Fmat_{22} = c_4 + 2$. Hence $\tilde b = -c_3$,
$\Sigma = 2 + c_4 - c_3^2$ and $\gfac = (1 + c_3^2/\Sigma)^{-1} =
1 - c_3^2/(2 + c_4)$.
\end{proof}

\subsection{Fixed-control asymptotics}

\begin{proof}[Proof of Theorem~\ref{thm:t9}]
Each column of $z$ has mean zero, so $\E\psi(\xi) = 0$. Write
$\Lambda_N(\theta) = N^{-1}\Psi_N(\theta)$ and
$\lambda_N(\theta) = \E\Lambda_N(\theta)$. With $\lambda(u) =
\E\psi(\xi - u)$, $\lambda_N(\theta) = N^{-1}\sum_t d_t(\theta)\,
\lambda(r_t(\theta) - r_t(\theta_0))$. Differentiating at $\theta_0$ and
using $\lambda(0) = 0$ and $\lambda'(0) = -\E\psi'(\xi) = -h^{\top}\bvec =
-\kap$ (differentiation under $\E$ is part of the differentiability
hypothesis), the Jacobian of $\lambda_N$ at $\theta_0$ is $-\kap Q_N$. By the
equicontinuity of the derivatives and $Q_N \to Q \succ 0$, there are
$\varepsilon_0 > 0$ and $\mu > 0$ such that
$\delta^{\top}\lambda_N(\theta_0 + \delta) \le -\mu\|\delta\|^2$ for
$\|\delta\| \le \varepsilon_0$ and all large $N$. Fix
$\varepsilon \in (0, \varepsilon_0]$. On the sphere
$\|\delta\| = \varepsilon$,
\[
\delta^{\top}\Lambda_N(\theta_0 + \delta)
\le -\mu\varepsilon^2
 + \varepsilon\sup_{\|\delta\| \le \varepsilon}
   \|\Lambda_N - \lambda_N\|,
\]
which is negative with probability tending to one by the uniform LLN.
$\Lambda_N$ is continuous in $\theta$, since $\psi$ is continuous and
$r_t$ is $C^1$. A continuous field $\Lambda$ on the closed ball
$B = \{\|\theta - \theta_0\| \le \varepsilon\}$ with
$(\theta - \theta_0)^{\top}\Lambda(\theta) < 0$ on $\partial B$ has a zero
in $B$. Otherwise $\theta \mapsto \theta_0 + \varepsilon\Lambda(\theta)/
\|\Lambda(\theta)\|$ maps $B$ continuously into $\partial B \subset B$; by
Brouwer's theorem it has a fixed point $\theta^{*}$, and that point
satisfies $(\theta^{*} - \theta_0)^{\top}\Lambda(\theta^{*}) =
\varepsilon\|\Lambda(\theta^{*})\| > 0$, a contradiction. So for each
$\varepsilon$, with probability tending to one, a root exists within
$\varepsilon$ of $\theta_0$. Letting $\varepsilon = \varepsilon_N \downarrow
0$ slowly enough yields a sequence of roots with
$\hat\theta_N \to_p \theta_0$.
\end{proof}

\begin{proof}[Proof of Theorem~\ref{thm:t10}]
Let $\hat\theta$ be a consistent root and $\nu_N(\theta) =
N^{-1/2}(\Psi_N(\theta) - \E\Psi_N(\theta))$. Stochastic equicontinuity
gives $\nu_N(\hat\theta) = \nu_N(\theta_0) + o_p(1)$. Since
$\E\Psi_N(\theta_0) = 0$, $\nu_N(\theta_0) = N^{-1/2}\sum_t d_t\psi(\xi_t)$.
Then $0 = N^{-1/2}\Psi_N(\hat\theta)$ reads
\[
0 = N^{-1/2}\textstyle\sum_t d_t\psi(\xi_t)
 + \sqrt{N}\lambda_N(\hat\theta) + o_p(1).
\]
By the differentiability of Theorem~\ref{thm:t9},
$\lambda_N(\hat\theta) = -\kap Q_N(\hat\theta - \theta_0)
+ o_p(\|\hat\theta - \theta_0\|)$. The first term is $O_p(1)$ by the CLT,
so $\sqrt N\|\hat\theta - \theta_0\|\,(\kap\lambda_{\min}(Q) + o_p(1)) =
O_p(1)$, and therefore
$\sqrt N(\hat\theta - \theta_0) = (\kap Q)^{-1}N^{-1/2}\sum_t
d_t\psi(\xi_t) + o_p(1)$. The summands are independent with covariance
$d_td_t^{\top}\E\psi^2 = \kap\,d_td_t^{\top}$ by \eqref{eq:selfdual}, so
the CLT gives the limit $N(0, \kap Q)$. Hence
$\sqrt N(\hat\theta - \theta_0) \Rightarrow
N(0, (\kap Q)^{-1}\kap Q(\kap Q)^{-1}) = N(0, \kap^{-1}Q^{-1})$. Least
squares has asymptotic covariance $c_2 Q^{-1}$ on the same design, so the
ratio is $1/(c_2\kap) = \gfac$.
\end{proof}

\begin{proof}[Proof of Theorem~\ref{thm:t9prime}]
\emph{SC1 $\Rightarrow$ SC2.} First, $\lambda(0) = \E\psi(\xi) = 0$
because every column of the dictionary is centred
(Definition~\ref{def:dictionary}). Each column of the dictionary is nondecreasing
in $\xi$: the anchor $\xi$, $\varphi_i^{+}$ because $(\xi^{+})^p$ is
nondecreasing, and $\varphi_i^{-}$ because $\xi^{-}$ is nonincreasing. So
$h \ge 0$ makes $\psi$ nondecreasing. Moreover $h \ne 0$, because
$\bvec_1 = 1$. If the anchor weight is positive, $\psi$ is strictly
increasing. Otherwise some rung weight is positive, and $\psi$ is strictly
increasing on the closed half-line of that rung. For $u > 0$ and $\xi$ in
the interior of that half-line, $\psi(\xi - u) < \psi(\xi)$, by
monotonicity through the origin when $\xi - u$ crosses it. This half-line
has positive probability by (A1). Since $\psi(\xi - u) \le \psi(\xi)$
everywhere, $\lambda(u) < \lambda(0) = 0$. For $u < 0$ the inequalities
reverse: $\psi(\xi - u) \ge \psi(\xi)$ everywhere, and for $\xi$ in the
interior of the same half-line $\psi(\xi - u) > \psi(\xi)$, through the
origin if $\xi - u$ crosses it. So $\lambda(u) > 0$. That is SC2.

\emph{SC2 $\Rightarrow$ global uniqueness.} For $r_t(\theta) =
d_t^{\top}\theta$ with a full-rank fixed design,
$y_t - r_t(\theta_0 + \delta) = \xi_t - d_t^{\top}\delta$. The population
estimating function is therefore $N^{-1}\E\Psi_N(\theta_0 + \delta) =
N^{-1}\sum_t d_t\lambda(d_t^{\top}\delta)$, and
\[
\delta^{\top}N^{-1}\E\Psi_N(\theta_0 + \delta)
 = N^{-1}\textstyle\sum_t (d_t^{\top}\delta)\,\lambda(d_t^{\top}\delta)
 < 0
\]
unless $d_t^{\top}\delta = 0$ for every $t$, that is, unless
$\delta = 0$. So $\theta_0$ is the only root of the population equation.
The step uses $d_t(\theta) \equiv d_t$ and does not extend to nonlinear
regression functions.

\emph{The panel values.} The weight minimum $-3.41$ and the radii $u^{*}$
in the table are population quantities. They are computed by the gate
check behind tags T9b and T9c (Appendix~\ref{app:repro}): at the
population-selected controls of each cell it solves $h = \Fmat^{-1}\bvec$,
evaluates $\lambda(\pm u)$ by quadrature on $240$ equispaced
$u \in [0.05, 12]$, and records the first $u$ at which
$u\lambda(u) < 0$ fails. They are numerical scans, not analytic bounds,
which is how the statement reports them.
\end{proof}

\subsection{The feasible one-step}

\begin{proof}[Proof of Corollary~\ref{thm:t11}]
At $\theta_0$, $\E z_{\mathrm{raw}}(\xi_t) = m_0$ for every $t$, so
$\E G(\theta_0, h, m) = \bar d_N\,h^{\top}(m_0 - m)$. Differentiating in
$h$ gives $\bar d_N(m_0 - m)^{\top}$, which vanishes at $m = m_0$.
Differentiating in $m$ gives $-\bar d_N h^{\top}$. For (i), a first-order
error in $\hat h$, and with it in $\hat\Fmat$, $\hat\bvec$, and $\hat h =
\hat\Fmat^{-1}\hat\bvec$, therefore leaves $\E G$ unchanged; the remaining
plug-in $\hat\kap$ only rescales an $O_p(N^{-1/2})$ correction. For (ii),
an error $\hat m - m_0$ shifts the estimating function by
$-\bar d_N\,h^{\top}(\hat m - m_0)$. That is a scalar times the fixed
vector $\bar d_N$; after the update's normalization $(\kap Q_N)^{-1}$ it
lies along $Q^{-1}\bar d$. The constant of the resulting rank-one term is
Theorem~1 of \citet{kunch_rankone_zabolotnii_2026}.
\end{proof}

\begin{proof}[Proof of Theorem~\ref{thm:t11general}]
In the linear model, $\tilde\xi_t = \xi_t - d_t^{\top}\tilde\Delta$, and
\eqref{eq:onestep} reads $\sqrt N(\hat\theta - \theta_0) = \sqrt
N\tilde\Delta + (\hat\kap Q_N)^{-1}N^{-1/2}\sum_t d_t\hat\psi_t$. Because
$\hat m$ is the sample mean of $z_{\mathrm{raw}}(\tilde\xi_s)$,
$\sum_t d_t\hat\psi_t = \sum_t(d_t - \bar d_N)\,
z_{\mathrm{raw}}(\tilde\xi_t)^{\top}\hat h$: the gradient is demeaned
exactly. The vector $N^{-1/2}\sum_t(d_t - \bar d_N)
z_{\mathrm{raw}}(\tilde\xi_t)^{\top}$ is $O_p(1)$, so replacing $\hat h$ by
$h_0$ costs $o_p(1)$ (Corollary~\ref{thm:t11}). Expanding as in the proof
of Corollary~\ref{cor:t11prime}, where the condition
$\max_t\|d_t\|^2/N \to 0$ makes the remainder uniformly small and drives
the weighted law of large numbers,
\begin{multline*}
N^{-1/2}\textstyle\sum_t (d_t - \bar d_N)\,h_0^{\top}
 z_{\mathrm{raw}}(\tilde\xi_t)
 = N^{-1/2}\sum_t (d_t - \bar d_N)\,\psi_0(\xi_t)\\
 - \Bigl[N^{-1}\textstyle\sum_t (d_t - \bar d_N)d_t^{\top}\psi_0'(\xi_t)\Bigr]
   \sqrt N\tilde\Delta + o_p(1).
\end{multline*}
Here $\sum_t(d_t - \bar d_N)h_0^{\top}m_0 = 0$ was used to pass to
$\psi_0 = h_0^{\top}(z_{\mathrm{raw}} - m_0)$. The bracket converges in
probability to $\kap(Q - \bar d\bar d^{\top})$, because
$\E\psi_0' = h_0^{\top}\bvec = \kap$. Replacing $\bar d_N$ by $\bar d$ in
the first sum costs $(\bar d - \bar d_N)\,N^{-1/2}\sum_t\psi_0(\xi_t) =
o_p(1)$. With $\hat\kap \to_p \kap$,
\[
\sqrt N(\hat\theta - \theta_0)
 = \sqrt N\tilde\Delta
 + \kap^{-1}Q^{-1}N^{-1/2}\textstyle\sum_t (d_t - \bar d)\psi_0(\xi_t)
 - Q^{-1}(Q - \bar d\bar d^{\top})\sqrt N\tilde\Delta + o_p(1).
\]
The $\sqrt N\tilde\Delta$ terms combine to $Q^{-1}\bar d\bar
d^{\top}\sqrt N\tilde\Delta$, which is \eqref{eq:influence}.
\end{proof}

\begin{proof}[Proof of Proposition~\ref{prop:pcov}]
In the primary harness $Q_N = I_2$, so the intercept entry of the sandwich
is $\hat B_{11}/\hat\kap^2 = N^{-1}\sum_t\hat\psi_t^2/\hat\kap^2$. The
argument of Proposition~\ref{prop:t12}, with weights $1/N$ in place of
$x_t^2/N$, gives the limit $\kap/\kap^2 = 1/\kap = c_2\gfac$. The true
asymptotic variance is $c_2$ by Corollary~\ref{cor:price}. The interval
$\hat\beta_0 \pm z_{1-a/2}\sqrt{\hat\Sigma_{11}/N}$ therefore covers
$\beta_0$ iff $|Z| \le z_{1-a/2}\sqrt{\gfac} + o_p(1)$, where $Z =
\sqrt N(\hat\beta_0 - \beta_0)/\sqrt{c_2} \Rightarrow N(0,1)$. Its
coverage tends to $2\Phi(z_{1-a/2}\sqrt{\gfac}) - 1$, which is below
$1 - a$ when $\gfac < 1$. For the slope, Proposition~\ref{prop:t12} and
Corollary~\ref{cor:t11prime} give a consistent variance estimate and an
asymptotically normal pivot, so slope coverage is nominal.
\end{proof}
\section{Reproducibility: tags, gates, and the Lean layer}
\label{app:repro}

\subsection{Verification tags}

The code, configurations, frozen result files and Lean sources behind
every table, figure and verification tag of this paper are in the public
code supplement,
\url{https://github.com/SZabolotnii/Ku-HL-PATP-code-supplement}, whose
README maps each table and figure to the script and result file that
produce it.

Every theorem in this paper carries a tag naming a machine check in the
project's gate script (\texttt{scripts/verify\_theory.py} in the code
supplement), which runs symbolic verification (sympy, exact in the rung
indices $i, j$) for identities of the exponent map, and quadrature-based
population verification on concrete laws (Gaussian, Laplace, Student
$t_6$, and the AEPD panel) for oracle identities; population moments of
laws with unbounded support are integrated over $|\xi| \le 200$. The
statement-to-tag map is:

\begin{center}
\small
\begin{tabular}{lll}
\toprule
statement & tags & kind\\
\midrule
Prop.~\ref{prop:anchors} (anchors, separation) & P1, P4, P5 & symbolic\\
Prop.~\ref{prop:regdomain} (regular domain) & P2, P2b, P3, P6 & symbolic\\
Lem.~\ref{lem:variational}--\ref{lem:reduction}, Thm.~\ref{thm:t1}
 & T1a, T1b, T1c & symbolic + quadrature\\
Thm.~\ref{thm:t2} (reflection) & T2a, T2b & quadrature\\
Thm.~\ref{thm:t3} (Schur form) & T3a, T3b & algebraic/numeric\\
Thm.~\ref{thm:t4} (symmetric neutrality) & T4a--T4c ($S = 2..5$) & quadrature\\
Thm.~\ref{thm:t5}--\ref{thm:t6} (midpoint) & T5a ($S = 2..7$), T5b, T6, T6b
 & rank computation\\
Thm.~\ref{thm:t7} (Gaussian neutrality) & T7a--T7c & quadrature\\
Thm.~\ref{thm:t8} (scale invariance) & T8 & quadrature\\
Thm.~\ref{thm:cf1} (closed form + reductions) & CF1a--CF1e & quadrature\\
Thm.~\ref{thm:t9}--\ref{thm:t9prime} (identification) & T9a--T9c & population scan\\
Thm.~\ref{thm:t10}, Cor.~\ref{thm:t11} & T10, T11a, T11b & Monte Carlo evidence\\
Rem.~\ref{conj:cgen} (centring conventions) & --- & Monte Carlo, study \texttt{e2b}\\
Lem.~\ref{lem:q} (design constant) & L10.2a, L10.2b & numeric\\
Sec.~\ref{sec:ceiling} (conditioning ceiling) & W1a, W1b & numeric\\
Sec.~\ref{sec:wall} (selector wall) & S1a, S1b & population scan\\
\bottomrule
\end{tabular}
\end{center}

A passing tag is necessary for a statement to be listed as proved, but the
proof is the printed argument. Symbolic and quadrature checks are not
measure-theoretic or asymptotic-statistical proofs, and the Monte Carlo
tag on T10/T11 is evidence for an implementation, not a proof of a
theorem.

\subsection{The Lean layer}

The deterministic algebra is additionally formalized in Lean~4 (mathlib):
the exponent map with its anchors, separation, and the exact regular
domain; the basis and its reflection action; the midpoint degeneracy; the
diagonal nesting; and the block structure of the dictionary. The
formalization covers pointwise identities and finite-dimensional linear
algebra only; matrix-analytic statements (reflection in matrix form, rank
theorems, Schur equality conditions) and everything probabilistic remain
outside it. A Lean theorem here certifies algebra, never asymptotics.

\end{document}